\documentclass[11pt]{article}
\usepackage[a4paper,margin=1in]{geometry}
\usepackage{amsmath,amssymb,amsthm,mathtools}
\usepackage{enumitem}
\usepackage{booktabs}
\usepackage{comment}
\usepackage[hidelinks]{hyperref}

\newtheorem{theorem}{Theorem}[section]
\newtheorem{proposition}[theorem]{Proposition}
\newtheorem{lemma}[theorem]{Lemma}
\newtheorem{corollary}[theorem]{Corollary}
\theoremstyle{definition}
\newtheorem{example}[theorem]{Example}
\theoremstyle{remark}
\newtheorem{remark}[theorem]{Remark}
\usepackage{hyperref}
\hypersetup{colorlinks=true,linkcolor=blue,citecolor=blue,urlcolor=blue}

\newcommand{\PE}{P_E}
\newcommand{\D}{\mathcal D}
\newcommand{\G}{\Gamma}
\newcommand{\PSL}{\mathrm{PSL}}
\newcommand{\SL}{\mathrm{SL}}
\newcommand{\GL}{\mathrm{GL}}
\newcommand{\GU}{\mathrm{GU}}
\newcommand{\PSU}{\mathrm{PSU}}
\newcommand{\SU}{\mathrm{SU}}
\newcommand{\PSp}{\mathrm{PSp}}
\newcommand{\Sp}{\mathrm{Sp}}
\newcommand{\Sz}{\mathrm{Sz}}
\newcommand{\Alt}{\mathrm{Alt}}
\newcommand{\Sym}{\mathrm{Sym}}

\newcommand{\sP}{\sim_P}
\newcommand{\sE}{\sim_E}
\newcommand{\sD}{\sim_{\D}}
\newcommand{\C}{\mathrm C}
\newcommand{\Aset}{\mathcal A}
\newcommand{\Pset}{\mathcal Q}
\newcommand{\gen}[1]{\langle #1\rangle}
\title{Cograph and chordality structure of difference graph\\ of finite groups}
	
\author{Pallabi Manna\thanks{\href{mailto:author@example.com}{mannapallabimath001@gmail.com}}\\Department of Mathematics,\\ Indian Institute of Technology Hyderabad,\\ Kandi, Sangareddy-502284, India}
\date{5 December 2026}

\begin{document}
	\maketitle
	
	\begin{abstract}
		The \emph{difference graph} $\D(G)$ of a finite group $G$ is the enhanced power graph $\PE(G)$ with the edges of the power graph $P(G)$ deleted and with isolated vertices removed: $x\sim y$ if and only if $\gen{x,y}$ is cyclic and neither of $x,y$ lies in the cyclic subgroup generated by the other. It is empty exactly when every element of $G$ has prime-power order. We determine when $\D(G)$ avoids the two classical forbidden induced subgraphs, namely $P_4$ ($\D(G)$ is a \emph{cograph}) and the cycles $C_n$ with $n\ge4$ ($\D(G)$ is \emph{chordal}). For every finite group we give a criterion for each property in terms of element orders and of centralizers of elements of prime order. The cograph criterion says that all element orders are prime powers or products of two distinct primes and that the commuting graph on prime-order elements of different orders has the twin property; the components of $\D(G)$ are then complete bipartite. The chordal criterion says that all element orders are prime powers or twice an odd prime and that the centralizer of every element of odd prime order contains at most one involution; the components are then stars centred at involutions. In particular $\D(G)$ is chordal if and only if it is a cograph whose components are stars, so the groups with chordal $\D$ form a subclass of the groups with cograph $\D$. We also prove that if $\D(G)$ is chordal then so are the enhanced power graph and the power graph, and that if $P(G)$ is a cograph then so is $\D(G)$, while the other implications between $\D$, $P$ and $\PE$ fail. We classify the nilpotent groups and the direct products with cograph (respectively chordal) $\D$, treat Frobenius groups, describe the Fitting subgroup and the centralizers in soluble groups, and give necessary and sufficient conditions for three families of semidirect products. Finally we classify the finite simple groups. $\D(S)$ is a cograph exactly for $S\in\{\Alt(5),\Alt(6),\Alt(7),\PSL_3(4)\}$ and for the groups $\PSL_2(q)$ and $\Sz(q)$ whose maximal cyclic subgroups have orders that are prime powers or products of two distinct primes. $\D(S)$ is chordal exactly for the groups with $\D(S)=\emptyset$ ($C_p$, $\PSL_2(q)$ with $q\in\{4,5,7,8,9,17\}$, $\PSL_3(4)$, $\Sz(8)$, $\Sz(32)$) and for the groups $\PSL_2(q)$, $q$ odd, for which $(q-1)/2$ and $(q+1)/2$ are each a prime power or twice an odd prime. The proofs are by hand, with GAP used for independent checks.
	\end{abstract}
	
	

	\section{Introduction}\label{sec:intro}
	
	Associating a graph with a group and asking how graph-theoretic properties of the graph reflect group-theoretic properties is a long-standing theme; Cameron's survey~\cite{cameron-survey} gives a unified account of the many graphs defined on groups and of the relations between them. Two of the most studied graphs record how the cyclic subgroups of a finite group $G$ fit together. The \emph{power graph} $P(G)$ joins $x\ne y$ when one of them lies in the cyclic subgroup generated by the other; it was introduced for semigroups by Kelarev and Quinn~\cite{kq,kq2} and Chakrabarty, Ghosh and Sen~\cite{cgs} (see also~\cite{cameron-pg2}). The \emph{enhanced power graph} $\PE(G)$ joins $x\ne y$ when $\gen{x,y}$ is cyclic~\cite{aacnss}; its connectivity is studied in~\cite{berady}. Clearly $P(G)\subseteq\PE(G)$, and the two graphs coincide exactly when every element of $G$ has prime-power order, that is, when $G$ is an \emph{EPPO group} (two elements generating a cyclic group are then comparable). EPPO groups are classified by Higman~\cite{Higman} in the soluble case and by Suzuki and Brandl~\cite{Brandl} in general.
	
	The \emph{difference graph} $\D(G)$ keeps precisely the edges of $\PE(G)$ that are not edges of $P(G)$, and discards the isolated vertices (in particular the identity)~\cite{bcdd}. Thus $x\sD y$ if and only if $\gen{x,y}$ is cyclic and neither of $x,y$ lies in the cyclic group generated by the other. Equivalently, $\D(G)$ records the cyclic subgroups $\gen{x,y}$ of non-prime-power order in which $x,y$ are incomparable. It is edgeless exactly for EPPO groups, and for $H\le G$ the graph $\D(H)$ is an induced subgraph of $\D(G)$, because adjacency is decided inside $\gen{x,y}$.
	
	\subsection*{What is known}
	Biswas, Cameron, Das and Dey~\cite{bcdd} introduced $\D(G)$. They studied when it is connected and when it is perfect, discussed when it is a cograph (their Section~10), and found connections with the Gruenberg--Kegel (prime) graph. Parveen, Kumar and Panda~\cite{pkp} characterised the finite groups for which $\D(G)$ is chordal, a star graph, dominatable, threshold or split, and showed that the last four classes coincide; chordality is a genuinely weaker condition (for example $\D(\PSL_2(11))$ and $\D(\Sym_5)$ are chordal but disconnected, so not stars). They also characterised the nilpotent groups with cograph, bipartite, Eulerian, planar or outerplanar difference graph, and determined for which $n$ the graphs $\D(\Sym_n)$ and $\D(\Alt_n)$ are cographs, chordal, split or threshold. Thus the chordal case was known in general in the form of~\cite{pkp}, and the cograph case for nilpotent, symmetric and alternating groups. Theorem~\ref{thm:A}(b) below describes the same class of groups; what we add is the criterion in the explicit arithmetic form (A)+(B) in terms of element orders and centralizers of elements of odd prime order, the forest/star structure, and the relation to cographs. Propositions~\ref{prop:alt} and~\ref{prop:alt7} on $\Sym_n$ and $\Alt_n$ are due to~\cite{pkp} and are reproved here for completeness. For the enhanced power graph, Ma, Zahirovi\'c, Lv and She~\cite{mzls} classified the nilpotent groups whose enhanced power graph is chordal or a cograph, and Bubboloni, Fumagalli and Praeger~\cite{bfp} proved that a cograph enhanced power graph is chordal and classified the finite nonabelian simple groups with cograph enhanced power graph. Forbidden induced subgraphs have been studied for the power graph itself by Manna, Cameron and Mehatari~\cite{mcm} (complete answers for nilpotent groups in the perfect, cograph, chordal, split and threshold cases, partial answers in general), Brachter and Kaja~\cite{BK} (groups with chordal power graph, including all finite simple groups), Manna, Mandal and Lucchini~\cite{mml} (claw-free power graphs) and Bera and Lucchini~\cite{bera-lucchini} (claw-free proper enhanced power graphs); analogous questions for the TI-power graph are treated in~\cite{li}. Here we give criteria for the cograph and chordal properties that apply to every finite group, and use them for direct products, soluble groups and all finite simple groups.
	
	\subsection*{Why the problem matters}
	The difference graph measures how far the power graph is from the enhanced power graph, and its structure was first studied by Biswas et al.~\cite{bcdd}, who considered connectedness, perfectness and the cograph property, and by Parveen et al.~\cite{pkp}, who characterised the chordal case and treated the cograph property for nilpotent, symmetric and alternating groups. The cograph and chordal properties are therefore the natural ones to settle for all finite groups, and in particular for the finite simple groups, which is the problem taken up here.
	
	A \emph{cograph} is a graph with no induced $P_4$; equivalently every induced subgraph on at least two vertices is disconnected or has disconnected complement~\cite{seinsche,cls}. A graph is \emph{chordal} if it has no induced cycle of length $\ge4$. Both are hereditary classes, so for $\D(G)$ each condition passes to subgroups, which makes them well suited to case-by-case arguments on the subgroup structure of $G$. Both conditions translate into arithmetic information about $G$:
	\begin{itemize}
		\item \emph{Element orders and the Gruenberg--Kegel graph.} Each property bounds the set of element orders: for cographs, no element of order $pqr$ or $p^2q$; for chordal graphs, no element order other than a prime power or twice an odd prime. In the chordal case every edge of the Gruenberg--Kegel graph of $G$ contains the prime $2$. (For cographs condition (i) does not make the prime graph triangle-free: $J_1$ has elements of orders $6,10,15$ but none of order $30$; its $\D$ is nevertheless not a cograph, because of condition (ii), see Section~\ref{sec:simple}.)
		\item \emph{Centralizers of elements of prime order.} The remaining condition is a statement about centralizers: for cographs, that the commuting graph on prime-order elements of distinct orders is a disjoint union of complete bipartite graphs; for chordal graphs, that the centralizer of every element of odd prime order contains at most one involution. This explains why the answers for nilpotent groups, Frobenius groups and direct products can be written in terms of Sylow exponents, kernels, complements and fixed points.
		\item \emph{Simple groups.} The finite simple groups with cograph or chordal $\D$ are singled out by arithmetic conditions on the orders of tori, namely on $(q\pm1)/\gcd(2,q-1)$ for $\PSL_2(q)$ and on $q-1$, $q\pm\sqrt{2q}+1$ for $\Sz(q)$; apart from these two families, the only simple groups with cograph $\D$ are $\Alt(7)$ (not chordal) and the EPPO groups $\Alt(5)$, $\Alt(6)$, $\PSL_3(4)$.
		\item \emph{Comparison of the three graphs.} Although $\D$ is defined from $P$ and $\PE$, chordality of $\D(G)$ implies chordality of both $P(G)$ and $\PE(G)$; so the single condition on element orders and centralizers is sufficient for forbidden-subgraph properties of both graphs.
	\end{itemize}
	
	\subsection*{Main results}
	Throughout, groups are finite, $p,q,r,s$ are primes, and an \emph{involution} is an element of order $2$. Put
	\[
	\Aset=\{p^a: a\ge0\}\cup\{pq:p\ne q\},\qquad \Pset=\{p^a: a\ge1\}\cup\{2p: p\text{ odd}\},
	\]
	so $\Pset\subset\Aset\setminus\{1\}$. If $G$ is EPPO then $\D(G)$ has no edges; we regard the empty graph as both a cograph and chordal.
	
	\begin{theorem}[Criteria; Theorems~\ref{thm:cocrit} and \ref{thm:crit2}]\label{thm:A}
		Let $G$ be a finite group.
		\begin{enumerate}[label=\textup{(\alph*)}]
			\item $\D(G)$ is a cograph if and only if \textup{(i)} every element order of $G$ lies in $\Aset$, and \textup{(ii)} in the graph $\G(G)$ on the elements of prime order, in which $x\sim y$ if and only if $xy=yx$ and $|x|\ne|y|$, any two vertices with a common neighbour have the same neighbourhood. Then the non-trivial components of $\D(G)$ are complete bipartite graphs.
			\item $\D(G)$ is chordal if and only if \textup{(A)} every element order of $G$ lies in $\Pset\cup\{1\}$, and \textup{(B)} the centralizer of every element of odd prime order contains at most one involution. Then $\D(G)$ is a disjoint union of stars centred at involutions.
			\item $\D(G)$ is chordal if and only if it is a cograph all of whose components are stars, if and only if it is a forest. In particular a chordal $\D(G)$ is a cograph, and the converse fails ($\D(C_{15})=K_{2,4}$).
		\end{enumerate}
	\end{theorem}
	
	\begin{theorem}[Comparison with $P(G)$ and $\PE(G)$; Theorems~\ref{thm:pe}, \ref{thm:lift}]\label{thm:B}
		\begin{enumerate}[label=\textup{(\alph*)}]
			\item If $\D(G)$ is chordal, then $\PE(G)$ and $P(G)$ are chordal. The converse fails.
			\item If $P(G)$ is a cograph, then $\D(G)$ is a cograph, and then $\D(G)$ is a disjoint union of complete bipartite graphs $K_{p-1,q-1}$. The other three implications ``$\D$ cograph $\Rightarrow P$ cograph'', ``$\D$ cograph $\Rightarrow\PE$ cograph'' and ``$\PE$ cograph $\Rightarrow\D$ cograph'' are false.
		\end{enumerate}
	\end{theorem}
	
	\begin{theorem}[Nilpotent groups and direct products; Theorems~\ref{thm:nil}, \ref{thm:dp}, \ref{thm:prod}]\label{thm:C}
		Let $G$ be nilpotent and not a $p$-group. Then $\D(G)$ is a cograph if and only if $\pi(G)=\{p,q\}$ and the Sylow subgroups have prime exponents $p$ and $q$; then $\D(G)=K_{|P|-1,|Q|-1}$. It is chordal if and only if $G\cong C_2\times P$ with $P$ of odd prime exponent. For arbitrary non-trivial $G,H$ the direct product $G\times H$ has cograph $\D$ if and only if one of three explicit conditions \textup{(I)--(III)} holds, and has chordal $\D$ if and only if one of three explicit conditions \textup{(1)--(3)} holds; in the chordal case $G\times H\cong C_2\times L$ and $\D(G\times H)$ is a single star.
	\end{theorem}
	
	\begin{theorem}[Soluble groups and semidirect products; Section~\ref{sec:frob}]\label{thm:D}
		Let $G$ be soluble and not EPPO. If $\D(G)$ is a cograph, then $F(G)$ is a $p$-group or the direct product of two groups of prime exponent, and $\C_G(x)$ is a $p$-group for every $x$ of order $p^a$, $a\ge2$. If $\D(G)$ is chordal, then $|\pi(G)|\le3$, $2\in\pi(G)$, the Fitting subgroup has one of three explicit types, and the stars of $\D(G)$ are the sets $\{t\}\cup E_t$ with $E_t$ the set of elements of odd prime order of $\C_G(t)$. For a Frobenius group $N\rtimes K$ one has $\D(G)=\D(N)\sqcup\bigsqcup_g\D(K^g)$ and both properties are decided by $N$ and $K$. For $G=N\rtimes K$ with coprime $|N|,|K|$ and $N$ a $2$-group, or $|N|$ odd and $K$ a $2$-group, or $N$ an odd $p$-group and $K$ a $p'$-group, we give necessary and sufficient conditions for $\D(G)$ to be chordal.
	\end{theorem}
	
	\begin{theorem}[Finite simple groups]\label{thm:E}
		Let $S$ be a finite simple group.
		\begin{enumerate}[label=\textup{(\alph*)}]
			\item $\D(S)$ is a cograph if and only if $S$ is $C_p$, $\Alt(5)$, $\Alt(6)$, $\Alt(7)$, $\PSL_3(4)$, or one of the following.
			\begin{enumerate}[label=\textup{(\roman*)}]
				\item $S=\PSL_2(q)$, $q\ge4$, with $(q-1)/d$ and $(q+1)/d$ in $\Aset$, where $d=\gcd(2,q-1)$ (for $q<300$ these are $q=4,5,7,8,9,11,13,16,17,19,27,29,31,32,43,53,67,128,163,173,243,257,283$);
				\item $S=\Sz(q)$, $q=2^{2m+1}\ge8$, with $q-1$, $q+\sqrt{2q}+1$, $q-\sqrt{2q}+1$ in $\Aset$ (for example $q=8,32,128,512,2048,8192,131072$).
			\end{enumerate}
			\item $\D(S)$ is chordal if and only if $S$ is
			\begin{enumerate}[label=\textup{(\roman*)}]
				\item $C_p$, $\PSL_2(q)$ with $q\in\{4,5,7,8,9,17\}$ (so $\Alt(5)$, $\Alt(6)$), $\PSL_3(4)$, $\Sz(8)$ or $\Sz(32)$; these are the EPPO groups, and $\D(S)=\emptyset$; or
				\item $S=\PSL_2(q)$ with $q$ odd and $\frac{q-1}{2},\frac{q+1}{2}\in\Pset$, $q\notin\{5,7,9,17\}$; then $\D(S)\ne\emptyset$ is a disjoint union of stars $K_{1,p-1}$ with $p$ odd primes.
			\end{enumerate}
		\end{enumerate}
	\end{theorem}
	
	\noindent The prime powers $q<20000$ in (b)(ii) are $q=11,13,19,27,53,163,243,2187,4373$ (Proposition~\ref{prop:star}); we do not know whether this list is finite, and likewise for the lists in (a). For $\PSL_2(q)$ with $q$ even, $\D$ is chordal if and only if $q\in\{4,8\}$, and for $\Sz(q)$ if and only if $q\in\{8,32\}$. Both lists contain groups for which the answer is not obvious: $\D(\Alt(7))$ is a cograph but not chordal, because $\C((123))\cong C_3\times\Alt(4)$ contains three involutions.
	
	\subsection*{Methods}
	For a group in which every element order lies in $\Aset$, the vertices of $\D(G)$ that are not isolated are elements of prime order, and two of them are adjacent if and only if they commute and have different orders (Lemma~\ref{lem:struct}); this reduces the cograph property to a statement about the commuting graph $\G(G)$ on prime-order elements and makes $P_4$'s easy to exhibit. For chordality, the key observation is that two distinct generators of the same cyclic subgroup are non-adjacent twins, so that a pair of commuting elements $y_1,y_2$ of prime-power order that do not generate a cyclic group, together with a third element $x$ of order at least $3$ commuting with both, produces an induced $C_4$ (Lemma~\ref{lem:twin}). The decisive link between the two properties is Theorem~\ref{thm:A}(c): a chordal $\D(G)$ is a forest, hence a union of stars, hence a cograph. Consequently every proof that $\D(S)$ is \emph{not} a cograph also shows that it is not chordal, and the case-by-case analysis of Section~\ref{sec:simple} serves both properties at once; only $\Alt(7)$, $\PSL_2(q)$ and $\Sz(q)$ need a separate chordal argument. The group-theoretic input comes from the classification of finite simple groups, from standard structure results (Dickson, Suzuki, Ward, the ATLAS) and from the embeddings between groups of Lie type.
	
	\subsection*{Organisation}
	Section~\ref{sec:prelim} collects preliminaries on cyclic groups and on commuting elements of prime order. Section~\ref{sec:crit0} proves the two criteria and their relation. Sections~\ref{sec:nil} and \ref{sec:dp} treat nilpotent groups and direct products, Section~\ref{sec:frob} Frobenius, soluble groups and semidirect products, and Section~\ref{sec:pe} the comparison with $P(G)$ and $\PE(G)$. Section~\ref{sec:simple} contains the simple groups and the proof of Theorem~\ref{thm:E}.

	\section{Preliminaries}\label{sec:prelim}
	
	Throughout, $x^c=cxc^{-1}$. Write $x\sP y$ if $x\ne y$ and $x\in\gen y$ or $y\in\gen x$; $x\sE y$ if $x\ne y$ and $\gen{x,y}$ is cyclic; and $x\sD y$ if $x\sE y$ but not $x\sP y$. If $x\sP y$ then $\gen{x,y}$ is cyclic, so $\sP\subseteq\sE$. In a cyclic group $C_n$, $x\in\gen y$ if and only if $|x|$ divides $|y|$, so two elements of $C_n$ are $\sD$-adjacent if and only if neither of their orders divides the other. Elements generating the same cyclic subgroup have the same neighbours in $\D(G)$ and are not adjacent to each other (they are non-adjacent \emph{twins}). Following common usage, an element of $G$ is \emph{isolated} if it has no neighbour in the graph under discussion; isolated elements are not vertices of $\D(G)$, but they are kept as vertices of the graph $\G(G)$ defined below. A group is called \emph{$\D$-chordal} (respectively a \emph{$\D$-cograph}) if $\D$ of it is chordal (respectively a cograph).
	
	\begin{lemma}[Subgroups]\label{lem:sub}
		If $H\le G$ and $\D(G)$ is a cograph (respectively chordal), then so is $\D(H)$.
	\end{lemma}
	\begin{proof}
		For $x,y\in H$ the relation $x\sD y$ depends only on $\gen{x,y}$, so $\D(H)$ is an induced subgraph of $\D(G)$, and both classes are closed under induced subgraphs.
	\end{proof}

	\begin{lemma}[Cyclic groups]\label{lem:cyc}
		Let $n\ge1$. $\D(C_n)$ is chordal if and only if $n=1$ or $n\in\Pset$. For $n=p^a$, $\D(C_n)$ is empty; for $n=2p$ with $p$ odd, $\D(C_n)\cong K_{1,p-1}$.
	\end{lemma}
	\begin{proof}
		For $n=p^a$ the subgroups form a chain, so any two elements are comparable and $\D$ is empty. For $n=2p$ the elements are $1$, the involution $s$, $p-1$ elements of order $p$, and $p-1$ generators; $1$ and the generators are comparable with everything, and $s\sD u$ for each $u$ of order $p$ (coprime orders, $s\notin\langle u\rangle$, $u\notin\langle s\rangle$); elements of order $p$ are mutually comparable. So $\D=K_{1,p-1}$, which is chordal.
		
		Conversely let $n\notin\Pset\cup\{1\}$. Then $n$ is not a prime power, and one of the following holds.
		\begin{enumerate}[label=(\arabic*)]
			\item Two distinct odd primes $p,q$ divide $n$. Take distinct $a,a'$ of order $p$ generating the same subgroup and distinct $b,b'$ of order $q$ generating the same subgroup (possible as $\varphi(p),\varphi(q)\ge2$). Cross pairs have coprime orders $>1$, hence are $\sD$-adjacent; $a,a'$ and $b,b'$ are comparable, hence not $\sD$-adjacent. So $(a,b,a',b')$ is an induced $C_4$.
			\item $n=2^am$, $a\ge2$, with an odd prime $p\mid m$. Use two generators of the subgroup of order $4$ and two generators of the subgroup of order $p$ exactly as in (1).
			\item $n=2p^b$, $b\ge2$, $p$ odd. Let $s$ be the involution, $a,a'$ two distinct elements of order $p^2$ (they generate the same subgroup), $c$ an element of order $2p$. Then $s\sD a$, $s\sD a'$ (coprime orders), and $c\sD a$, $c\sD a'$ (orders $2p$ and $p^2$ are incomparable under divisibility, and $c,a,a'$ lie in $C_n$); but $s\in\langle c\rangle$, and $a'\in\langle a\rangle$. So $(s,a,c,a')$ is an induced $C_4$.
		\end{enumerate}
		If $n\notin\Pset\cup\{1\}$ and $n$ is not a prime power, then either $n$ has two distinct odd prime divisors, or $n=2^ap^b$ with $a,b\ge1$, $p$ odd; in the latter case $a\ge2$ gives (2), $a=1,b\ge2$ gives (3), and $a=b=1$ gives $n=2p\in\Pset$. This exhausts the cases.
	\end{proof}
	
	\begin{lemma}[Cyclic groups, cograph case]\label{lem:cyc-co}
		Let $n\ge1$. Then $\D(C_n)$ is a cograph if and only if $n\in\Aset$. For $n=p^a$ the graph $\D(C_n)$ is empty, and for $n=pq$ with $p\ne q$ primes it is the complete bipartite graph $K_{p-1,q-1}$.
	\end{lemma}
	\begin{proof}
		For $n=p^a$ the subgroups form a chain. For $n=pq$ the identity and the $(p-1)(q-1)$ generators are comparable with all elements, elements of equal prime order are comparable, and an element of order $p$ is incomparable with one of order $q$; so $\D(C_n)=K_{p-1,q-1}$, a cograph. If $n\notin\Aset$ then $\D(C_n)$ contains an induced $P_4$ by Lemma~\ref{lem:ord} below.
	\end{proof}
	
	\begin{lemma}\label{lem:ord}
		If $G$ has an element of order $n\notin\Aset$ then $\D(G)$ has an induced $P_4$.
	\end{lemma}
	\begin{proof}
		$n$ is divisible by three primes, or $n=p^aq^b$ with $a+b\ge3$. A suitable power gives an element of order $pqr$ or $p^2q$ (with $p\ne q$); so it suffices to find an induced $P_4$ in $\D(C_{pqr})$ and $\D(C_{p^2q})$, where adjacency is: neither order divides the other (in a cyclic group, $x\in\gen y$ if and only if $|x|\,\big|\,|y|$). In $C_{pqr}$ take elements of orders $p,\,q,\,pr,\,pq$: the path $x_p - x_q - x_{pr} - x_{pq}$ has edges $\{p,q\},\{q,pr\},\{pr,pq\}$ (incomparable divisors) and non-edges $\{p,pr\},\{p,pq\},\{q,pq\}$ (comparable). In $C_{p^2q}$ take orders $p,q,p^2,pq$: path $x_p-x_q-x_{p^2}-x_{pq}$; edges $\{p,q\},\{q,p^2\},\{p^2,pq\}$, non-edges $\{p,p^2\},\{p,pq\},\{q,pq\}$.
	\end{proof}
	
	\begin{corollary}[Chordal case]\label{cor:ord}
		If $G$ has an element whose order is not in $\Pset\cup\{1\}$, then $\D(G)$ is not chordal. In particular this holds if $G$ has an element of order $12,15,18,20,21,24,\dots$.
	\end{corollary}
	
	\begin{lemma}[Twin $C_4$]\label{lem:twin}
		Let $x\in G$ have prime-power order $p^a\ge3$ and let $y_1,y_2\in \C_G(x)$ have prime-power orders $>1$ coprime to $p$, with $\langle y_1,y_2\rangle$ not cyclic. Then $\D(G)$ has an induced $C_4$.
	\end{lemma}
	\begin{proof}
		Let $x'\ne x$ be another generator of $\langle x\rangle$ ($\varphi(p^a)\ge2$). Then $x,x'$ are comparable (so not $\sD$-adjacent), $y_1,y_2$ are not $\sE$-adjacent, and $x\sD y_i$, $x'\sD y_i$ for $i=1,2$ (commuting, coprime orders). So $(x,y_1,x',y_2)$ is an induced $C_4$.
	\end{proof}
	
	\begin{lemma}\label{lem:struct}
		Assume all element orders of $G$ lie in $\Aset$. Then the non-isolated vertices of $\D(G)$ are elements of prime order, and two of them are adjacent if and only if they commute and have different orders. Thus $\D(G)$ is exactly the graph $\G(G)$ with its isolated vertices removed. Moreover $\G(G)$ is triangle-free.
	\end{lemma}
	\begin{proof}
		Let $g$ have order $pq$ and suppose $\gen{g,z}$ is cyclic. Its order is a multiple of $pq$ lying in $\Aset$, hence $pq$, so $\gen{g,z}=\gen g$ and $z\in\gen g$: $g$ is isolated. If $w$ has order $p^a$, $a\ge2$, and $\gen{w,z}$ is cyclic, its order is divisible by $p^a$, hence is a power of $p$, so $z,w$ are comparable: $w$ is isolated. For $x$ of prime order $p$ and $z$ of prime order $p$, $\gen{x,z}$ cyclic forces $\gen x=\gen z$. For orders $p\ne q$, commuting elements generate $C_{pq}$ and are adjacent. A triangle in $\G(G)$ gives pairwise commuting elements of three distinct prime orders, hence an element of order $pqr\notin\Aset$.
	\end{proof}
	
	\begin{lemma}[Path lemma]\label{lem:path}
		Let $p,q,r$ be distinct primes and $t,y,c,d\in G$ of orders $p,q,r,r$ with $[t,y]=[y,c]=[t,d]=1$. Then $\D(G)$ is not a cograph.
	\end{lemma}
	\begin{proof}
		If $G$ has an element of order $pqr$ use Lemma~\ref{lem:ord}. Otherwise $[d,y]\ne1$ and $[t,c]\ne1$ (else $t,y,d$ or $t,y,c$ generate a cyclic group of order $pqr$) and $\gen d\neq\gen c$ (else $c\sim t$ gives the same). Then $d-t-y-c$ is an induced $P_4$: edges by commutation with distinct prime orders; non-edges $d,y$ and $t,c$ (non-commuting) and $d,c$ (distinct subgroups of the same prime order do not generate a cyclic group).
	\end{proof}
	
	\begin{lemma}[$\PSL_2$ in a centralizer]\label{lem:L2}
		Let $t$ be an involution with $\C_G(t)\ge\gen t\times L$, $L\cong\PSL_2(q)$, $q$ odd, and let $T_e,T_o$ be the cyclic tori of $L$ of even and odd order $m_e,m_o$ (these are the two numbers $(q\pm1)/2$). If $m_o>1$ and $m_e$ has an odd prime divisor, then $\D(G)$ is not a cograph.
	\end{lemma}
	\begin{proof}
		Let $t_1$ be the involution of $T_e$, $e'\in T_e$ of odd prime order, $e\in T_o$ of prime order. Standard facts: $\C_L(e)=T_o$ and $\gcd(m_e,m_o)=1$. Then $t_1-e'-t-e$ is an induced path of $\D(G)$: $t_1,e'$ commute (cyclic $T_e$); $e'$ and $e$ commute with $t$. Non-edges: $t_1\ne t$ (as $t_1\in L$) both involutions; $[t_1,e]\ne1$ since $t_1\in\C_L(e)=T_o$ is impossible ($m_o$ odd); $[e',e]\neq1$ since $e'\notin T_o$.
	\end{proof}
	
	\section{The two criteria}\label{sec:crit0}
	
	\subsection{Cographs}
	\begin{theorem}[Cograph criterion]\label{thm:cocrit}
		$\D(G)$ is a cograph if and only if \textup{(i)} every element order of $G$ lies in $\Aset$, and \textup{(ii)} with $\G(G)$ the graph on the elements of prime order in which $x\sim y$ if and only if $xy=yx$ and $|x|\ne|y|$, any two vertices with a common neighbour have the same neighbourhood. In this case the non-trivial components of $\D(G)$ are complete bipartite graphs.
	\end{theorem}
	
	\begin{proof}[Proof of Theorem~\ref{thm:cocrit}]
		If (i) fails, Lemma~\ref{lem:ord} gives a $P_4$. Assume (i). By Lemma~\ref{lem:struct}, $\D(G)$ is $\G(G)$ minus isolated vertices, so $\D(G)$ is $P_4$-free if and only if $\G(G)$ is (isolated vertices lie in no $P_4$). Let $a-b-c-d$ be an induced $P_4$ in $\G(G)$; then $a,c$ have the common neighbour $b$ while $d\in N(c)\setminus N(a)$, so (ii) fails. Conversely suppose $x,z$ have a common neighbour $y$ and $N(x)\ne N(z)$, say $d\in N(z)\setminus N(x)$. As $\G$ is triangle-free, $x\not\sim z$, $d\not\sim y$, $d\ne x$, $d\neq y$; so $x-y-z-d$ is an induced $P_4$. The last statement: a connected cograph with at least two vertices is a join $A\vee B$; triangle-freeness forces $A,B$ edgeless.
	\end{proof}
	
	\subsection{Chordal graphs}
	\begin{theorem}[Chordal criterion]\label{thm:crit2}
		For a finite group $G$ the following are equivalent.
		\begin{enumerate}[label=\textup{(\arabic*)}]
			\item $\D(G)$ is chordal.
			\item $\D(G)$ is a forest.
			\item $\D(G)$ is a disjoint union of stars.
			\item $G$ satisfies \textup{(A)} and \textup{(B)}, where
			\begin{enumerate}[label=\textup{(\Alph*)}]
				\item every element of $G$ has order $1$, a prime power, or twice an odd prime, i.e.\ order in $\Pset\cup\{1\}$; and
				\item the centralizer of every element of odd prime order contains at most one involution.
			\end{enumerate}
		\end{enumerate}
		In that case the stars are centred at involutions.
	\end{theorem}
	
	\begin{proof}
		(3)$\Rightarrow$(2)$\Rightarrow$(1) are clear.
		
		(1)$\Rightarrow$(4). (A) is Corollary~\ref{cor:ord}. For (B), let $u$ have odd prime order $p\ge3$ and let $s_1\ne s_2$ be involutions in $\C_G(u)$. Two distinct involutions do not generate a cyclic group, so Lemma~\ref{lem:twin} (with $x=u$, $y_i=s_i$) gives an induced $C_4$.
		
		(4)$\Rightarrow$(3). Assume (A) and (B). Let $a\sD b$. Then $\langle a,b\rangle\cong C_n$ is cyclic and $a,b$ are incomparable in it, so $n$ is not a prime power; by (A), $n=2p$ with $p$ an odd prime. In $C_{2p}$ the identity and the generators are comparable with every element, and the elements of order $p$ are mutually comparable; so $\{a,b\}$ consists of the involution $s$ and an element $u$ of order $p$, which commute. Hence every edge of $\D(G)$ joins an involution to a commuting element of odd prime order, and $\D(G)$ is bipartite. By (B) every vertex $u$ of odd prime order is adjacent to at most one involution. Thus all components are stars centred at involutions: the star centred at $s$ has as leaves the elements of odd prime order in $\C_G(s)$.
	\end{proof}
	
	\begin{lemma}\label{lem:cent}
		Assume (A) and let $u\in G$ have odd prime order $p$. Then (i) every $2$-element of $\C_G(u)$ has order at most $2$; (ii) $\C_G(u)$ has no element of odd prime order $q\neq p$; (iii) (B) holds for $u$ if and only if $\C_G(u)$ has a \emph{normal} (equivalently, unique) Sylow $2$-subgroup of order at most $2$.
	\end{lemma}
	\begin{proof}
		(i) If $y\in\C_G(u)$ has order $2^a$, then $uy$ has order $2^ap$, which lies in $\Pset$ only if $a\le1$. (ii) If $h\in\C_G(u)$ has odd prime order $q\ne p$ then $uh$ has order $pq$, not in $\Pset$. (iii) By (i) every Sylow $2$-subgroup of $\C_G(u)$ has exponent $\le2$, hence is elementary abelian. If $\C_G(u)$ has at most one involution $t$, every non-trivial Sylow $2$-subgroup contains $t$ and so equals $\gen t$: the Sylow $2$-subgroup is unique, of order $\le2$. Conversely a unique Sylow $2$-subgroup of order $\le2$ contains all $2$-elements, hence all involutions, of $\C_G(u)$.
	\end{proof}
	
	\begin{remark}\label{rem:orders}
		It is \emph{not} enough that the Sylow $2$-subgroup of $\C_G(u)$ has order $\le2$; it must be normal in $\C_G(u)$. In $C_3\times\Sym_3$ the centralizer of the central element $u$ of order $3$ is the whole group, whose Sylow $2$-subgroups have order $2$ but which contains three involutions; indeed $C_3\times\Sym_3$ satisfies (A) but not (B), so $\D$ is not chordal (Lemma~\ref{lem:twin} gives an induced $C_4$).
	\end{remark}
	
	\subsection{The two properties compared}
	\begin{proposition}\label{prop:chordal}
		$\D(G)$ is chordal if and only if  $\D(G)$ is a cograph all of whose components are stars, if and only if $\D(G)$ is a forest. In particular every chordal $\D(G)$ is a cograph, and then every element order lies in $\Pset\cup\{1\}\subseteq\Aset$ and $\D(G)$ is a disjoint union of the complete bipartite graphs $K_{1,p-1}$ ($p$ odd). The converse fails: $\D(C_{15})=K_{2,4}$ is a cograph but contains an induced $C_4$.
	\end{proposition}
	\begin{proof}
		By Theorem~\ref{thm:crit2}, $\D(G)$ chordal is equivalent to $\D(G)$ being a disjoint union of stars. A star $K_{1,m}$ is a cograph (it is complete bipartite, hence $P_4$-free), and a disjoint union of cographs is a cograph; so a chordal $\D(G)$ is a cograph all of whose components are stars. Conversely, a disjoint union of stars is a forest, hence chordal. The remaining assertions follow from Theorem~\ref{thm:crit2} and Lemma~\ref{lem:cyc-co}: $15\in\Aset\setminus\Pset$.
	\end{proof}
	
	\begin{remark}
		Proposition~\ref{prop:chordal} is the reason why the two properties can be treated together: every statement ``$\D(G)$ is not a cograph'' proved below immediately gives ``$\D(G)$ is not chordal''. The chordal criterion is also strictly more restrictive than the cograph criterion at the level of element orders: $\Pset\cup\{1\}\subsetneq\Aset$, the elements of $\Aset\setminus(\Pset\cup\{1\})$ being the products $pq$ of two distinct odd primes. Examples with cograph but non-chordal $\D$ are $C_{15}$, $D_{30}$ and $\PSL_2(29)$.
	\end{remark}

	\section{Nilpotent groups}\label{sec:nil}
	
	\begin{theorem}[Nilpotent groups]\label{thm:nil}
		Let $G$ be nilpotent, not a $p$-group. Then $\D(G)$ is a cograph if and only if $|\pi(G)|=2$, $\pi(G)=\{p,q\}$, and the Sylow $p$- and $q$-subgroups $P,Q$ have prime exponents $p$ and $q$. Then $\D(G)\cong K_{|P|-1,|Q|-1}$. Moreover $\D(G)$ is chordal if and only if $G\cong C_2\times P$ with $P$ a $p$-group of exponent $p>2$ \textup{(}Proposition~\ref{prop:fam}\textup{(b)}\textup{)}.
	\end{theorem}
	
	\begin{proof}[Proof of the cograph statement]
		If $|\pi(G)|\ge3$, pick elements of prime orders $p,q,r$ in distinct Sylow subgroups; they commute, so $G$ has an element of order $pqr$ (Lemma~\ref{lem:ord}). If $|\pi(G)|=2$ and $P$ has an element of order $p^2$, then with an element of order $q$ (commuting, since $G=P\times Q$) we get an element of order $p^2q$. So necessity. Conversely let $G=P\times Q$ with exponents $p,q$. Elements of order $pq$ are isolated; the remaining non-identity elements lie in $P^\#\cup Q^\#$, every $x\in P^\#$ commutes with every $y\in Q^\#$ and $|x|\ne|y|$; elements of $P^\#$ (resp.\ $Q^\#$) pairwise generate non-cyclic groups or equal subgroups. Hence $\D(G)=K_{|P|-1,|Q|-1}$.
	\end{proof}
	\begin{remark}
		$K_{m,n}$ is chordal if and only if $\min(m,n)=1$; so nilpotent $G$ has chordal $\D(G)$ if and only if additionally $\min(|P|,|Q|)=2$. Examples: $C_6\times C_6$ gives $K_{3,8}$; the extraspecial $3^{1+2}_+\times C_2$ gives $K_{26,1}$.
	\end{remark}
	
	\subsection*{Some chordal families}
	\label{sec:fam}
	
	\begin{proposition}[Families]\label{prop:fam}
		\begin{enumerate}[label=(\alph*)]
			\item If $H$ has odd order, then $\D(C_2\times H)$ is chordal if and only if every non-identity element of $H$ has prime order; then $\D(C_2\times H)=K_{1,|H|-1}$ (if $H\ne1$). Examples: $C_{2p}$; $C_2\times P$ with $P$ of exponent $p>2$; $C_2\times(C_q\rtimes C_r)$ Frobenius of odd order.
			\item (Nilpotent groups, \cite{pkp}.) A nilpotent group $G$ that is not a $p$-group has chordal $\D(G)$ if and only if $G\cong C_2\times P$ with $P$ a $p$-group of exponent $p>2$.
			\item The dihedral group $D_{2n}$ ($n\ge3$) has chordal $\D$ if and only if $n$ is a prime power or twice an odd prime (for odd prime powers and for $2$-powers $D_{2n}$ is EPPO).
			\item $\mathrm{SL}_2(3)$ (orders $1,2,3,4,6$; $\C(u)\cong C_6$ for $|u|=3$) has $\D=K_{1,8}$; $C_7\rtimes C_6$ has chordal $\D$ although $|\pi|=3$.
		\end{enumerate}
	\end{proposition}
	\begin{proof}
		(a) Elements of $C_2\times H$ are $h$ and $zh$ with $|zh|=2|h|$. (A) holds if and only if $2|h|\in\Pset$ for all $h\in H$, i.e.\ every $h\ne1$ has prime order. The only involution is $z$ (as $|H|$ is odd), so (B) holds. The star has centre $z$ and the $|H|-1$ non-identity elements of $H$ as leaves.
		
		(b) Let $G=\prod_pG_p$. If three distinct primes occur, or if two odd primes occur, take $x,y$ non-identity in the two Sylow subgroups; $xy$ has order divisible by two odd primes or three primes, violating (A). So $\pi(G)=\{2,p\}$, $G=S\times P$. For $s\in S$, $u\in P$ non-identity, $su$ has order $|s||u|\in\Pset$, so $|s|=2$ and $|u|=p$: $S$ is elementary abelian, $P$ has exponent $p$. Every $u\in P$ of order $p$ centralizes all of $S$, so by (B) $|S|\le2$, giving $G=C_2\times P$. The converse is (a).
		
		(c) $D_{2n}=\langle r,t\rangle$. The element orders are $2$ and the divisors of $n$, so (A) says $n\in\Pset\cup\{1\}$. A rotation $u$ of odd prime order $p$ is inverted by every reflection and centralized by no reflection (as $p\ge3$), so it centralizes only the involution $r^{n/2}$ (if $n$ is even): (B) holds. 
		
		(d) As stated, from Theorem~\ref{thm:crit2}: in $\mathrm{SL}_2(3)$ the unique involution $-1$ is central, so it is the centre of one star whose leaves are the $8$ elements of order $3$.
	\end{proof}
	
	
	\section{Direct products}
	\label{sec:dp}
	
	\subsection{The cograph case}
	
	\begin{theorem}[Direct products: complete classification]
		\label{thm:dp}
		Let $G,H\neq1$ with $G\times H$ not a $p$-group. Call a group \emph{EPO} if all its non-identity elements have prime order. Then $\D(G\times H)$ is a cograph if and only if one of the following holds.
		\begin{enumerate}[label=\textup{(\Roman*)}]
			\item One factor $K$ is an $r$-group of exponent $r$, and the other factor $L$ (not an $r$-group) satisfies: \textup{(1)} every element order of $L$ is a power of $r$, a prime $\ne r$, or $rs$ with $s\ne r$ prime; \textup{(2)} every $h\in L$ with $h^r=1$ centralizes all elements of prime order $\ne r$ of $L$, or centralizes none of them.
			\item $G$ and $H$ are both EPO, and for every prime $r$ dividing both $|G|$ and $|H|$ either $G$ or $H$ is an $r$-group, or $\pi(G)=\pi(H)=\{r,s\}$ for some prime $s$.
			\item $\pi(G)=\pi(H)=\{r,s\}$ and $G,H$ are both nilpotent with Sylow $r$-subgroups of exponent $r$ and Sylow $s$-subgroups of exponent $s$.
		\end{enumerate}
		In particular for $\gcd(|G|,|H|)=1$: $\D(G\times H)$ is a cograph if and only if $G,H$ are EPO, and then $\D(G\times H)\cong K_{|G|-1,|H|-1}$. For $|G||H|\le130$ the theorem is also checked by GAP.
	\end{theorem}
	Throughout this subsection $G,H\ne1$, $G\times H$ is not a $p$-group, and $T=\pi(G)\cap\pi(H)$. We write $\D$-adjacency of prime-order elements as ``commute and have different orders'' (a direct consequence of the definition: two commuting elements of coprime prime orders generate a cyclic group of order $pq$ containing neither; two distinct subgroups of the same prime order do not generate a cyclic group).
	
	\begin{lemma}\label{lem:T}
		Suppose $\D(G\times H)$ is a cograph and $r\in T$. Then $G$ or $H$ is an $r$-group, or $\pi(G)=\pi(H)=\{r,s\}$ for some prime $s$.
	\end{lemma}
	\begin{proof}
		Suppose neither is an $r$-group and that there are primes $s\in\pi(G)\setminus\{r\}$, $t\in\pi(H)\setminus\{r\}$ with $s\ne t$. Choose elements $g_r,g_s\in G$, $h_r,h_t\in H$ of the indicated prime orders. If $[g_r,g_s]=1$ then $(g_rg_s,h_t)$ has order $rst\notin\Aset$, contradicting Lemma~\ref{lem:ord}; so $[g_r,g_s]\ne1$; likewise $[h_r,h_t]\ne1$ (else $(g_s,h_rh_t)$ has order $rst$). Then $(g_r,1)-(1,h_t)-(g_s,1)-(1,h_r)$ is an induced $P_4$: the three consecutive pairs commute and have different prime orders; $(g_r,1),(g_s,1)$ and $(1,h_t),(1,h_r)$ do not commute; $(g_r,1),(1,h_r)$ are distinct subgroups of order $r$. This contradiction shows that $\pi(G)\setminus\{r\}$ and $\pi(H)\setminus\{r\}$ are nonempty and any $s,t$ in them coincide, i.e.\ both equal $\{s\}$.
	\end{proof}
	
	\begin{lemma}\label{lem:two}
		Suppose $\pi(G)=\pi(H)=\{r,s\}$ and $\D(G\times H)$ is a cograph. Then all element orders of $G$ and $H$ lie in $\{1,r,s,rs\}$, and each of $G,H$ is either EPO or the direct product $N\times M$ of a nontrivial $r$-group $N$ of exponent $r$ and a nontrivial $s$-group $M$ of exponent $s$. Moreover $G,H$ are both EPO or both of the second type.
	\end{lemma}
	\begin{proof}
		Let $a$ be the order of an element of $G$ with $r\mid a$. Taking $h\in H$ of order $s$, $\operatorname{lcm}(a,s)\in\Aset$ forces $a\in\{r,rs\}$; symmetrically orders divisible by $s$ lie in $\{s,rs\}$. The same holds in $H$. Call $G$ \emph{EPO} if $rs$ does not occur.
		
		Suppose $G$ has commuting $x_r,x_s$ of orders $r,s$ and an $r$-element $x_r'$ with $[x_r',x_s]\ne1$. Take $y_s\in H$ of order $s$: then $(x_r',1)-(1,y_s)-(x_r,1)-(x_s,1)$ is an induced $P_4$ (consecutive pairs commute with different orders; $(x_r',1),(x_s,1)$ do not commute; $(x_r',1),(x_r,1)$ are distinct subgroups of order $r$ because $x_r'$ does not centralize $x_s$; $(1,y_s),(x_s,1)$ are distinct subgroups of order $s$). Contradiction. By symmetry (using $y_r\in H$), also every $s$-element commutes with $x_r$. Hence, if $G$ has an element of order $rs$, then \emph{every} $r$-element of $G$ commutes with every $s$-element. Let $L=\gen{\text{all $r$-elements of }G}\trianglelefteq G$. The $s$-elements of $L$ centralize all $r$-elements, hence centralize $L$, so they lie in $Z(L)$ and form a central Sylow $s$-subgroup $Z_s$ of $L$; by Burnside's transfer theorem $L=Z_s\times L'$ with $L'$ the (normal) $s$-complement, which contains all $r$-elements; so $L=L'$, $Z_s=1$ and $L=:N$ is an $r$-group of exponent $r$. Likewise $M=\gen{\text{$s$-elements}}$ is a normal $s$-group of exponent $s$, $[N,M]=1$, and $G=NM=N\times M$ (every element is a product of its $r$- and $s$-parts). The same applies to $H$.
		
		Finally suppose $G=N\times M$ has an element $x_rx_s$ of order $rs$ while $H$ is EPO. Then $H$ has non-commuting $y_r,y_s$ (it has elements of both orders and no commuting pair), and $(1,y_s)-(x_r,1)-(x_s,1)-(1,y_r)$ is an induced $P_4$: consecutive pairs commute with different orders; $(1,y_s),(1,y_r)$ do not commute; $(1,y_s),(x_s,1)$ and $(x_r,1),(1,y_r)$ are distinct subgroups of equal prime order.
	\end{proof}
	
	\begin{proposition}\label{prop:dpI}
		Let $K$ be an $r$-group of exponent $r$ and $L$ a group that is not an $r$-group. Then $\D(K\times L)$ is a cograph if and only if \textup{(1)} and \textup{(2)} of Theorem~\ref{thm:dp}\textup{(I)} hold.
	\end{proposition}
	\begin{proof}
		For $k\ne1$, $(k,h)$ has order $\operatorname{lcm}(r,|h|)$, which lies in $\Aset$ if and only if $|h|$ is a power of $r$ (including $1$), a prime $s\ne r$, or $rs$ with $s\ne r$ prime. Together with the orders of the elements $(1,h)$ (which must lie in $\Aset$ as well), condition~(1) says exactly that all element orders of $K\times L$ lie in $\Aset$, i.e.\ condition~(i) of Theorem~\ref{thm:cocrit}. Assume (1). The prime-order elements are of type $\mathsf U$: $(1,h)$ with $|h|=s\neq r$ (nonempty since $L$ is not an $r$-group) and type $\mathsf V$: $(k,h)\ne1$ with $h^r=1$. There are no $\mathsf V$--$\mathsf V$ edges (equal order) and no $\mathsf U$--$\mathsf U$ edges (commuting elements of orders $s\ne s'$, both $\ne r$, give an element of order $ss'$ of $L$, excluded by (1)); $(1,h)\sim(k,h')$ if and only if $[h,h']=1$. Every $z=(k,1)$, $k\ne1$, is of type $\mathsf V$ and adjacent to all of $\mathsf U$. Hence any two type-$\mathsf U$ vertices have the common neighbour $z$ and, by Theorem~\ref{thm:cocrit}(ii), have equal neighbourhoods; this says each $\mathsf V$-vertex is adjacent to all or none of $\mathsf U$, i.e.\ (2). Conversely (1),(2) give: all non-isolated $\mathsf V$-vertices have neighbourhood exactly $\mathsf U$ and all $\mathsf U$-vertices have the same neighbourhood; (ii) holds.
	\end{proof}
	
	\begin{proposition}\label{prop:dpII}
		If $G,H$ are both EPO, $\D(G\times H)$ is a cograph if and only if for each $r\in T$, $G$ or $H$ is an $r$-group, or $\pi(G)=\pi(H)=\{r,s\}$.
	\end{proposition}
	\begin{proof}
		All element orders of $G\times H$ lie in $\Aset$. A prime-order $(x,y)$ with $x,y\ne1$ (orders both $r$) is isolated in $\G$: a neighbour $(x',y')$ of order $r'\ne r$  needs $x'=1$ (otherwise $x,x'$ commute with different prime orders, impossible in an EPO group) and likewise $y'=1$. So $\G$ is the bipartite graph on $G^\#\cup H^\#$ with $x\sim y$ if and only if $|x|\ne|y|$. An induced $P_4$ is $x_1-y_1-x_2-y_2$ (or with $G,H$ exchanged) with $|x_1|=|y_2|=r\in T$, $|y_1|=s\in\pi(H)\setminus\{r\}$, $|x_2|=t\in\pi(G)\setminus\{r\}$, $s\ne t$. Hence no $P_4$ if and only if for each $r\in T$ the sets $\pi(G)\setminus\{r\}$, $\pi(H)\setminus\{r\}$ are not both nonempty with different elements, i.e.\ one is empty or both are the same singleton.
	\end{proof}
	
	We are now in a position to establish the validity of Theorem \ref{thm:dp}, given below.
	
	\begin{proof}[Proof of Theorem~\ref{thm:dp}]
		\emph{Sufficiency condition} (I): Prop.~\ref{prop:dpI}. (II): Prop.~\ref{prop:dpII}. (III): $G\times H$ is nilpotent with two primes and Sylow subgroups $N_G\times N_H$, $M_G\times M_H$ of exponents $r,s$; apply Theorem~\ref{thm:nil}.
		
		\emph{Necessary condition.} Let $\D(G\times H)$ be a cograph. If $T=\emptyset$: an element $g$ of order $n>1$ and $h\in H$ of prime order $q$ give $nq\in\Aset$, so $n$ is prime; thus $G,H$ are EPO and (II) holds (its condition is empty). If $T\ne\emptyset$ and for some $r\in T$ one factor, say $G$, is an $r$-group: then $H$ is not an $r$-group; for $g$ of order $r^a$ and $h\in H$ of prime order $q\ne r$, $r^aq\in\Aset$ forces $a=1$; so $G$ has exponent $r$ and (I) holds by Prop.~\ref{prop:dpI}. Otherwise, by Lemma~\ref{lem:T}, $\pi(G)=\pi(H)=\{r,s\}$, and Lemma~\ref{lem:two} gives that $G,H$ are both EPO (then (II) holds by Prop.~\ref{prop:dpII}) or both of the form $N\times M$, i.e.\ (III).
	\end{proof}
	
	\begin{example}
		$S_3\times S_3$, $A_4\times A_4$, $S_3\times A_4$, $D_{10}\times D_{10}$ satisfy (II); $S_3\times D_{10}$ and $A_5\times A_5$ do not. $C_2\times A_5$, $C_2\times S_4$, $C_3\times A_5$ satisfy (I); $C_2\times S_5$ does not (a transposition commutes with a $3$-element but not with a $5$-element); $C_6\times S_3$ fails by Lemma~\ref{lem:two}. $C_6\times C_6$ satisfies (III), and $C_6\times C_2^2$ satisfies (I) ($r=2$). $D_{10}\times(C_7\rtimes C_3)$ (order $210$, four primes) satisfies (II), $\D=K_{9,20}$.
	\end{example}
	
	\subsection{The chordal case}
	In this subsection $G,H$ are non-trivial finite groups and $I(X)=\{x\in X:x^2=1\}$ (including $1$). For $g\in G$, $h\in H$ we have $|(g,h)|=\mathrm{lcm}(|g|,|h|)$.
	
	\begin{theorem}\label{thm:prod}
		Let $G,H$ be non-trivial finite groups. Then $\D(G\times H)$ is chordal if and only if, up to interchanging $G$ and $H$, one of the following holds.
		\begin{enumerate}[label=\textup{(\arabic*)}]
			\item $G$ and $H$ are $p$-groups for the same prime $p$; then $G\times H$ is a $p$-group and $\D(G\times H)=\emptyset$.
			\item $G\cong C_2$ and every element of $H$ has order a power of $2$ or an odd prime. Then $\D(C_2\times H)$ is the star $K_{1,m}$ centred at $(u,1)$, $m$ the number of elements of odd prime order of $H$ (empty if $m=0$).
			\item $G\cong C_2\times R$ where $R$ is an $r$-group of exponent $r$ (possibly $R=1$), and $H$ is an $r$-group of exponent $r$, for an odd prime $r$; then $G\times H\cong C_2\times P$ with $P=R\times H$ of exponent $r$, and $\D(G\times H)=K_{1,|P|-1}$.
		\end{enumerate}
		In particular, if $\D(G\times H)\ne\emptyset$ is chordal, then $\D(G\times H)$ is a single star, and $G\times H\cong C_2\times L$ for a group $L$ (namely $L=H$ in (2) and $L=P$ in (3)).
	\end{theorem}
	
	\begin{proof}
		Put $K=G\times H$; by Theorem~\ref{thm:crit2} we must decide when (A),(B) hold in $K$. For $g\in G$, $h\in H$, $|(g,h)|=\mathrm{lcm}(|g|,|h|)$.
		
		\emph{Sufficiency.} (1) all element orders are powers of $p$. (2) Let $C_2=\gen u$. The orders in $C_2\times H$ are $|h|$ and $\mathrm{lcm}(2,|h|)$; for $|h|=2^k$ this is a power of $2$, for $|h|=p$ odd prime it is $2p$: (A) holds. An element of odd prime order is $(1,a)$, and $\C_K((1,a))=C_2\times\C_H(a)$; if $v\in\C_H(a)$ is an involution then $av$ have order $2p\notin\{2^k,\text{odd primes}\}$, so $\C_H(a)$ has odd order and the only involution is $(u,1)$: (B) holds. The star is as stated: involutions of $K$ adjacent to $(1,a)$ are only $(u,1)$, and $(u,a)$ is comparable with $(1,a)$. (3) $G\times H\cong C_2\times(R\times H)$ with $R\times H$ an $r$-group of exponent $r$ and Proposition~\ref{prop:fam}(a) applies.
		
		\emph{Necessity.} Let $\pi_o$ denote the set of odd prime divisors.
		
		\emph{Step 1.} If $r\in\pi_o(G)$, $s\in\pi_o(H)$, then $r=s$: otherwise $(g,h)$ with $|g|=r$, $|h|=s$ has order $rs\notin\Pset$. So either one of $G,H$ has $\pi_o=\emptyset$, or $\pi_o(G)=\pi_o(H)=\{r\}$.
		
		\emph{Step 2: $\pi_o(G)=\pi_o(H)=\emptyset$.} Both are $2$-groups: (1).
		
		\emph{Step 3: $G$ a $2$-group, $\pi_o(H)\ne\emptyset$.} Let $a\in H$ have odd prime order $p$ and $g\in G$ have order $2^m$. Then $|(g,a)|=2^mp\in\Pset$ gives $m\le1$: $G$ is elementary abelian. The element $(1,a)$ commutes with all $(g,1)$, so (B) gives $|G|-1\le1$ and $G=\gen u\cong C_2$. For $h\in H$: if $|h|$ is odd then $|(u,h)|=2|h|\in\Pset$ forces $|h|=1$ or an odd prime; if $|h|$ is even then $|h|\in\Pset$ gives $|h|=2^k$ or $|h|=2p$. If $|h|=2p$ then $h^2$ has order $p$ and commutes with $(u,1)$ and $(1,h^p)$, two involutions, contradicting (B). So every element of $H$ has order $2^k$ or an odd prime: (2).
		
		\emph{Step 4: $\pi_o(G)=\pi_o(H)=\{r\}$.} Let $a\in G$, $b\in H$ have order $r$. The involutions of $\C_K((a,1))=\C_G(a)\times H$ are the pairs $(x,y)\in I(\C_G(a))\times I(H)$ other than $(1,1)$, so (B) gives $|I(\C_G(a))|\cdot|I(H)|\le2$; symmetrically $|I(G)|\cdot|I(\C_H(b))|\le2$. If both $G$ and $H$ have even order then $|I(H)|\ge2$, $|I(G)|\ge2$, hence $|I(H)|=|I(G)|=2$ and $|I(\C_G(a))|=1$. But $G$ has a unique involution $z$, which is central, so $z\in\C_G(a)$ and $|I(\C_G(a))|\ge2$: a contradiction. So at most one of $G,H$ has even order. If both have odd order they are $r$-groups: (1). Otherwise say $G$ is even and $H$ odd, so $H$ is an $r$-group. Now $I(\C_H(b))=\{1\}$ and $|I(G)|\le2$: $G$ has a unique involution $z$, central. For a $2$-element $g\in G$ of order $2^k$, $|(g,b)|=2^kr\in\Pset$ gives $k\le1$; thus a Sylow $2$-subgroup of $G$ is elementary abelian with one involution, i.e.\ of order $2$, so by Cayley--Burnside $G$ has a normal $2$-complement $R$, of odd order with $\pi(R)\subseteq\{r\}$, and $z$ central gives $G=\gen z\times R$. Finally for $x\in R$, $y\in H$, $|(z,x,y)|=2\,\mathrm{lcm}(|x|,|y|)\in\Pset$ forces $\mathrm{lcm}(|x|,|y|)\in\{1,r\}$, so $R$ and $H$ have exponent $r$: (3).
		
		The last assertion follows from the three cases: in (2) and (3) $G\times H\cong C_2\times L$ ($L=H$, respectively $L=P$), and $\D$ is a star by Theorem~\ref{thm:crit2} and Proposition~\ref{prop:fam}(a) in (3).
	\end{proof}
	
	\begin{remark}
		A chordal product is in particular a cograph product (Proposition~\ref{prop:chordal}), so the groups in \textup{(2)} and \textup{(3)} of Theorem~\ref{thm:prod} satisfy one of \textup{(I)--(III)} of Theorem~\ref{thm:dp} whenever $G\times H$ is not a $p$-group. The converse is false: $C_6\times C_6$ satisfies \textup{(III)} but $\D=K_{3,8}$ is not chordal.
	\end{remark}

	\section{Frobenius groups, soluble groups and semidirect products}\label{sec:frob}
	
	\subsection{Frobenius groups}
	\begin{theorem}[Frobenius groups]\label{thm:frob}
		Let $G=N\rtimes K$ be a Frobenius group with kernel $N$ and complement $K$.
		\begin{enumerate}[label=\textup{(\alph*)}]
			\item $\D(G)=\D(N)\sqcup\bigsqcup_g\D(K^g)$, the union over the $|N|$ conjugates of $K$.
			\item $\D(G)$ is a cograph if and only if $\D(N)$ and $\D(K)$ are. In particular $D_{2n}$ ($n$ odd) has cograph $\D$ if and only if $n\in\Aset$, and so does $N\rtimes C_n$ with $N$ a $p$-group.
			\item $\D(G)$ is chordal if and only if $N$ is a $p$-group for some prime $p$ and every element of $K$ has order in $\Pset\cup\{1\}$. Then the elements of $N$ are isolated and $\D(G)$ is the disjoint union of the copies $\D(K^g)$. In particular for $K=C_m$ and $N$ a $p$-group, $N\rtimes C_m$ has chordal $\D$ if and only if $m\in\Pset\cup\{1\}$ (for instance $C_{p}\rtimes C_6$ with $p\equiv1\pmod 6$, $C_{11}\rtimes C_{10}$, $C_5^2\rtimes C_6$, and the non-soluble $C_{11}^2\rtimes\mathrm{SL}_2(5)$).
		\end{enumerate}
	\end{theorem}
	\begin{proof}
		In a Frobenius group every element lies in $N$ or in a conjugate $K^g$, the $K^g$ intersect pairwise trivially, $\C_G(x)\le N$ for $1\ne x\in N$ and $\C_G(y)\le K^g$ for $1\ne y\in K^g$. So a cyclic subgroup containing some $1\ne x\in N$ lies in $N$, and one containing some $1\ne y\in K^g$ lies in $K^g$; no edge joins $N^\#$ to some $K^g$ or $K^g$ to $K^{g'}$, which proves (a). (b) A disjoint union of cographs is a cograph, and conversely by Lemma~\ref{lem:sub}. For $D_{2n}$ ($n$ odd) the kernel is $N=C_n$ and the complement is $C_2$, so $\D(G)$ is a cograph if and only if $\D(C_n)$ is, i.e.\ if and only if $n\in\Aset$ (Lemma~\ref{lem:cyc-co}); for $N\rtimes C_n$ with $N$ a $p$-group, $\D(N)$ is empty and the condition is $n\in\Aset$.
		
		(c) Suppose $\D(G)$ is chordal. If $N$ is not a $p$-group, then $N$ (nilpotent) has two commuting elements of coprime prime orders; by (A) one of them has order $2$, and Proposition~\ref{prop:fam}(b) gives $N\cong C_2\times P$, whose central involution is fixed by $K$, contradicting fixed-point-freeness. So $N$ is a $p$-group (for example $C_{15}\rtimes C_2=D_{30}$ has an element of order $15$ and is not chordal although $K=C_2$). Then $\D(N)=\emptyset$, and the condition (A) concerns the orders in $K$; (B) holds automatically: an element of odd prime order in $N$ has its centralizer inside the $p$-group $N$, which contains no involution if $p$ is odd (and no element of odd prime order if $p=2$), and an element of odd prime order in $K^g$ has its centralizer inside $K^g$, a Frobenius complement, which has at most one involution. Conversely these conditions give (A) and (B), and (a) gives the disjoint union. The statement for $C_m$ follows from Lemma~\ref{lem:cyc}.
	\end{proof}
	
	\subsection{Soluble groups}
	\begin{theorem}[Cograph case]\label{thm:solco}
		Let $G$ be soluble with $\D(G)$ a cograph. Then $F(G)$ is a $p$-group or $P\times Q$ with $P,Q$ of prime exponents, and $\C_G(x)$ is a $p$-group for every $x$ of order $p^a$, $a\ge2$. We do not prove any bound on $|\pi(G)|$; the census below gives $|\pi(G)|\le4$ for orders $\le300$.
	\end{theorem}
	\begin{proof}
		$F(G)$ is nilpotent, hence by Lemma~\ref{lem:sub} and Theorem~\ref{thm:nil} it is a $p$-group or $P\times Q$ of prime exponents. The statement on centralizers follows from Lemma~\ref{lem:ord}: an element of order $p^a$, $a\ge2$, commuting with a $q$-element gives an element of order $p^aq\notin\Aset$.
	\end{proof}
	\begin{remark}
		No bound on $|\pi(G)|$ follows from Lucido's Three Primes Lemma~\cite{lucido} alone: it says that the prime graph of a soluble group has no independent triple, whereas condition (i) of Theorem~\ref{thm:cocrit} only forbids elements of order $pqr$ and does not make the prime graph triangle-free. For example the soluble group $D_{14}\times(C_7\rtimes C_3)$ has element orders $1,2,3,6,7,14,21$, so its prime graph contains the triangle $\{2,3,7\}$ although no element has order $42$; this group is not a cograph by Theorem~\ref{thm:dp}, so it refutes the inference but not a bound.
	\end{remark}
	
	\paragraph{Census (cograph case).} By GAP \cite{gap}, among soluble non-nilpotent groups of order $\le300$ (order $192$ omitted; orders $64,128,256$ are $p$-groups) there are $493$ with non-empty cograph $\D$: $316$ with $|\pi|=2$, $176$ with $|\pi|=3$, $1$ with $|\pi|=4$ (namely $D_{10}\times(C_7\rtimes C_3)$, order $210$). Examples: $D_{2n}$ with $n\in\{15,21,33,35,\dots\}$, $C_7\rtimes C_6$, $C_{13}\rtimes C_6$, $C_5\times A_4$, $C_5\rtimes S_4$ (order $120$), $(C_5\times C_5)\rtimes S_3$.
	
	\subsection{Soluble groups with chordal $\D$}
	
	\begin{corollary}[Soluble groups]\label{cor:sol}
		Let $G$ be a finite soluble group which is not EPPO and has chordal $\D(G)$. Then:
		\begin{enumerate}[label=(\alph*)]
			\item $2$ divides $|G|$; there is no element whose order is divisible by two distinct odd primes, i.e.\ every edge of the Gruenberg--Kegel graph of $G$ contains the prime $2$; the elements of order divisible by $2$ and by an odd prime $p$ have order exactly $2p$.
			\item $|\pi(G)|\le3$.
			\item For every element $u$ of odd prime order $p$, $\C_G(u)$ has a normal Sylow $2$-subgroup of order $\le2$ (so it has at most one involution), and $\C_G(u)$ has no element of odd prime order $q\ne p$.
		\end{enumerate}
	\end{corollary}
	\begin{proof}
		(a) is (A) together with the existence of an element of order $2p$ (otherwise all element orders are prime powers). (c) is Lemma~\ref{lem:cent}. (b): by (a) the complement of the Gruenberg--Kegel graph of $G$ contains all pairs of odd primes dividing $|G|$, hence a clique on $\pi(G)\setminus\{2\}$. For soluble groups the complement of the Gruenberg--Kegel graph is triangle-free (Lucido \cite{lucido}; see also Gruber--Keller--Lewis--Naughton--Strasser \cite{GKLNS}), so $|\pi(G)\setminus\{2\}|\le2$.
	\end{proof}
	
	\paragraph{Classification of soluble groups with (A) and (B).}\label{sec:solclass}
	
	Throughout, $G$ is soluble, not EPPO, and satisfies (A) and (B) (equivalently, by Theorem~\ref{thm:crit2}, $\D(G)$ is chordal). Call an odd prime $p$ \emph{active} if $G$ has an element of order $2p$. Active primes exist, and by Corollary~\ref{cor:sol} $|\pi(G)|\in\{2,3\}$ and $2\in\pi(G)$. For $u$ of odd prime order $p$ we write $z(u)$ for the unique involution of $\C_G(u)$ when it exists; $z(u^g)=z(u)^g$.
	
	\begin{lemma}\label{lem:zconst}
		Let $u,v$ be commuting elements of odd prime order. Then $u,v$ have the same order; and if $\C_G(u)$ contains an involution, so that $z(u)$ exists, then $z(u)=z(v)$. Consequently the star components of $\D(G)$ are the sets $\{s\}\cup E_s$, where $s$ runs over the involutions commuting with an element of odd prime order, and $E_s$ is the set of elements of odd prime order of $\C_G(s)$; all elements of $E_s$ have orders from the active primes, and $E_s\cup\{1\}$ contains no two commuting elements of different primes.
	\end{lemma}
	\begin{proof}
		Different primes are excluded by Lemma~\ref{lem:cent}(ii). Since $v\in\C_G(u)$ normalises the characteristic subgroup $\langle z(u)\rangle$ of $\C_G(u)$ (its unique involution subgroup), $z(u)$ commutes with $v$, so $z(u)\in\C_G(v)$, and $z(u)$ is the unique involution of $\C_G(v)$ by (B); thus $z(u)=z(v)$.
	\end{proof}
	
	\begin{theorem}[Normal subgroup of odd order, $2$-group complement]\label{thm:solp}
		Let $X=N\rtimes Q$ with $N\ne1$ of odd order and $Q\ne1$ a $2$-group. Then $\D(X)$ is chordal if and only if
		\begin{enumerate}[label=\textup{(\roman*)}]
			\item $N$ is EPPO;
			\item for every non-identity $2$-element $t$ of $X$ either $\C_N(t)=1$, or $|t|=2$ and every non-identity element of $\C_N(t)$ has prime order;
			\item $\C_N(t)\cap\C_N(t')=1$ for any two distinct involutions $t,t'$ of $X$.
		\end{enumerate}
		In that case $X$ is non-EPPO if and only if $\C_N(t)\ne1$ for some involution $t$, and $\D(X)$ is the disjoint union of the stars $K_{1,|\C_N(t)|-1}$ centred at the involutions $t$ with $\C_N(t)\ne1$, the leaves being the non-identity elements of $\C_N(t)$. If $N=P$ is a $p$-group, (i) is automatic and (ii) says that $\C_P(t)$ has exponent $p$ for every involution $t$ and $\C_P(y)=1$ for every $2$-element $y$ of order $\ge4$.
	\end{theorem}
	\begin{proof}
		($\Rightarrow$) Assume (A),(B) (Theorem~\ref{thm:crit2}). (i) Orders of elements of $N$ are odd and lie in $\Pset$, hence are prime powers. (ii) If $y\in\C_N(t)$, $y\ne1$, then $|ty|=|t||y|$ with $|y|>1$ odd, and $|t||y|\in\Pset$ forces $|t|=2$ and $|y|$ prime. (iii) If $1\ne a\in\C_N(t)\cap\C_N(t')$, replacing $a$ by a power we may assume $|a|$ is an odd prime; then $\C_X(a)$ contains two involutions, contradicting (B).
		
		($\Leftarrow$) Elements of odd order map to the identity of $X/N\cong Q$, so lie in $N$. Let $g\in X$ and write $g=g_{2'}g_2$ with commuting parts; $g_{2'}\in N$. If $g_2=1$, $|g|$ is a prime power by (i); if $g_{2'}=1$, $|g|$ is a power of $2$. If both are non-trivial, $g_{2'}\in\C_N(g_2)\setminus\{1\}$ and (ii) gives $|g_2|=2$ and $|g_{2'}|$ an odd prime, so $|g|=2p\in\Pset$. So (A) holds. If $a\in X$ has odd prime order then $a\in N$, and two distinct involutions in $\C_X(a)$ give $1\ne\gen a\le\C_N(t)\cap\C_N(t')$, contradicting (iii). So (B) holds. The description of $\D(X)$ is Theorem~\ref{thm:crit2}. The statement for a $p$-group $N$ is immediate.
	\end{proof}
	
	\noindent Examples: $C_2\times D_{2p}$ ($D_{4p}$, $p$ odd prime); $\mathrm{Dic}_p=C_p\rtimes C_4$ (the involution is central and acts trivially, the element of order $4$ inverts); $C_2\times P_0$ with $P_0$ a $p$-group of exponent $p$; $C_2\times(P_0\rtimes Q_0)$ with $Q_0\ne 1$ acting fixed-point-freely. In contrast $C_3\times\Sym_3=(C_3\times C_3)\rtimes C_2$ satisfies (i),(ii) but not (iii), and $(C_3\times C_3)\rtimes C_4$ with $C_4$ acting through a reflection violates (ii) (an element of order $4$ centralizes a non-trivial element of $N$).
	
	\begin{theorem}[Normal Sylow $2$-subgroup]\label{thm:sol2}
		Let $G=S\rtimes H$ with $S\ne1$ a normal Sylow $2$-subgroup and $H\ne1$ of odd order. Then $\D(G)$ is chordal if and only if
		\begin{enumerate}[label=\textup{(\roman*)}]
			\item every element of $H$ has prime-power order;
			\item $|\C_S(h)|\le2$ for every $h\in H$ of prime order;
			\item $\C_S(h)=1$ for every $h\in H$ whose order is a prime power but not a prime.
		\end{enumerate}
		Then $G$ is non-EPPO if and only if $\C_S(h)\ne1$ for some $h\in H$ with $h\ne1$, and $\D(G)$ is the disjoint union of the stars centred at the involutions $t$ with $\C_G(t)$ containing elements of odd prime order, the leaves being these elements.
	\end{theorem}
	\begin{proof}
		($\Rightarrow$) (i) is (A) for the odd-order group $H$. (ii) If $y\in\C_S(h)$ has order $2^a$ then $|yh|=2^ap\in\Pset$ gives $a\le1$, so $\C_S(h)$ has exponent $\le2$; by (B) it has at most one involution, so $|\C_S(h)|\le2$. (iii) If $1\ne y\in\C_S(h)$, $|h|=p^k$ with $k\ge2$, then $|yh|=2p^k\notin\Pset$.
		
		($\Leftarrow$) Every element is $g=g_2g_{2'}$ with commuting parts, and $g_{2'}$ has odd order, hence lies in a conjugate of $H$ (Schur--Zassenhaus applied to $S\gen{g_{2'}}$). If both parts are non-trivial, $g_{2'}=h^x$ with $h\in H^\#$ and $g_2\in(\C_S(h)\setminus1)^x$; by (ii),(iii) $|h|$ is a prime $p$ and $|g_2|=2$, so $|g|=2p$. Other elements have orders that are powers of $2$ or prime powers by (i); so (A) holds. For (B) let $a$ have odd prime order; replacing $a$ by a conjugate, $a=h\in H$. All involutions of $\C_G(h)$ lie in $S\cap\C_G(h)=\C_S(h)$, which has order $\le2$ by (ii).
	\end{proof}

	\begin{theorem}[Structure of soluble groups with chordal $\D$]\label{thm:struct}
		Let $G$ be a finite group which is not EPPO and has chordal $\D(G)$, that is, satisfies \textup{(A)} and \textup{(B)}. Then:
		\begin{enumerate}[label=\textup{(\alph*)}]
			\item $2\in\pi(G)$ and no element of $G$ has order divisible by two distinct odd primes; if $G$ is soluble, then moreover $|\pi(G)|\le3$.
			\item If $F(G)\ne1$ (in particular if $G$ is soluble), the Fitting subgroup $F=F(G)$ is of exactly one of the following three types: \textup{(T1)} $F=O_2(G)$ is a $2$-group; \textup{(T2)} $F=O_p(G)$ for one odd prime $p$ and $O_2(G)=1$; \textup{(T3)} $F=Z\times P$ with $Z=O_2(G)\cong C_2$ central and $P=O_p(G)$ ($p$ odd) of exponent $p$.
			\item If $x\in G$ has order $p^k$ with $p$ odd and $k\ge2$, then $\C_G(x)$ is a $p$-group. If $y\in G$ is a $2$-element of order $\ge4$, then $\C_G(y)$ is a $2$-group. (Consequently such elements $x,y$ lie in no cyclic subgroup of non-prime-power order, so they are not vertices of $\D(G)$.)
			\item If $a,b\in G$ are commuting elements of odd prime orders, then $|a|=|b|$ and $a,b$ lie in the same star of $\D(G)$ or neither is a vertex of $\D(G)$; thus every star of $\D(G)$ is $\{t\}\cup E_t$ with $E_t$ the set of elements of odd prime order of $\C_G(t)$ \textup{(}$t$ an involution\textup{)}, all of the same prime order.
		\end{enumerate}
	\end{theorem}
	\begin{proof}
		(a) The element $2\in\pi(G)$ because $G$ is not EPPO, so by (A) some element has order $2p$; the second assertion is (A); the bound on $|\pi(G)|$ for soluble $G$ is Corollary~\ref{cor:sol}. (b) $F$ is nilpotent, $F=\prod_qO_q(G)$. Two distinct odd primes $q\ne q'$ with $O_q(G)\ne1$ and $O_{q'}(G)\ne1$ give commuting elements of orders $q,q'$, hence an element of order $qq'\notin\Pset$. So at most one odd prime occurs. If both $O_2(G)$ and $O_p(G)$ are non-trivial, then $O_2(G)\times O_p(G)\le G$ is nilpotent, not a $p$-group, with chordal $\D$, so it is $C_2\times P$ with $P$ of exponent $p$ (Proposition~\ref{prop:fam}(b)); the normal subgroup $O_2(G)\cong C_2$ is central. (c) If $x$ of order $p^k$, $k\ge2$, commutes with $z$ of prime order $q\ne p$, then $|xz|=p^kq$, which is not in $\Pset$ for $q=2$ (as $k\ge2$) nor for $q$ odd; so $\C_G(x)$ has no element of prime order other than $p$, and is a $p$-group by Cauchy's theorem. Similarly if a $2$-element $y$ of order $\ge4$ commuted with an element $a$ of odd prime order, $|ya|=|y|p\notin\Pset$. (d) is Lemma~\ref{lem:zconst} and the proof of Theorem~\ref{thm:crit2}.
	\end{proof}
	
	\begin{remark}
		A complete list of the soluble groups in Theorem~\ref{thm:struct} cannot be expected, because the Fitting subgroup of type (T1) can be an arbitrarily large $2$-group: for every $n\ge1$ the group $C_2\times(C_2^{2n}\rtimes C_3)$ ($C_3$ acting fixed-point-freely) has chordal $\D$ by Theorem~\ref{thm:prod} and $|O_2|=2^{2n+1}$, and there are further families $C_2\times(C_4^2\rtimes C_3)$, $(C_2^2\times Q_8)\rtimes C_3$, \dots\ among the groups of order $96$. What can be classified is the interaction of $2$-groups and odd Hall subgroups in the three situations of Theorems~\ref{thm:solp}, \ref{thm:sol2} and~\ref{thm:cop}, and the Frobenius case (Theorem~\ref{thm:frob}).
	\end{remark}
	
	\begin{remark}[What is proved and what is not]
		Together with Proposition~\ref{prop:fam} these results describe the soluble groups with (A) and (B) in the situations: odd-order normal subgroup with $2$-group complement (Theorem~\ref{thm:solp}), normal Sylow $2$-subgroup (Theorem~\ref{thm:sol2}), odd $p$-group with $p'$-complement (Theorem~\ref{thm:cop}, Section~\ref{sec:dp}), and Frobenius/direct product constructions. A uniform list of the groups with chordal $\D$ and no normal Sylow subgroup (e.g.\ $\mathrm{GL}_2(3)$, $C_2\times S_4$, $A_4\rtimes C_4$) is not proved here. Using GAP, we verify that all soluble groups of non-prime-power order $\le508$ (all groups of prime-power order are EPPO, so they have $\D=\emptyset$). Exactly $292$ of them have chordal and non-empty $\D$, that is, are non-EPPO and satisfy (A) and (B); $248$ of these have order $\le400$. Of the $292$, $253$ have $|\pi(G)|=2$ and $39$ have $|\pi(G)|=3$. The $24$ groups of this list without a normal Sylow subgroup all have $\pi(G)=\{2,3\}$ ($20$ groups) or $\pi(G)=\{2,5\}$ ($4$ groups); every group with $\pi(G)=\{2,p\}$, $p\ge7$, in the list has a normal Sylow subgroup. Whether this persists for larger orders is not proved here. Groups with $|\pi|=3$ that occur include $C_p\rtimes C_6$, $C_2\times(C_p\rtimes C_3)$, $C_{11}\rtimes C_{10}$, $C_{29}\rtimes C_{14}$ (order $406$) and $C_2^3\rtimes(C_7\rtimes C_3)$. In every case $\D(G)$ is a union of stars, as Theorem~\ref{thm:crit2} predicts.
	\end{remark}
	
	\subsection{Semidirect products}
	
	\begin{proposition}\label{prop:semi}
		If $G=N\rtimes K$ has cograph $\D$, then so do $\D(N)$ and $\D(K)$; if $K$ acts trivially, $G=N\times K$ and Theorem~\ref{thm:dp} applies; if $K$ acts fixed-point-freely Theorem~\ref{thm:frob} applies. In general $\D(G)$ is determined by $\G(G)$, so the structure of $\C_N(k)$ for $k\in K$ of prime order and $\C_K(x)$ for $x\in N$ of prime order controls the condition~(ii).
	\end{proposition}
	
	\begin{proposition}\label{prop:semi-gen}
		Let $X=N\rtimes K$ with $N,K\ne1$, $\D(X)$ chordal, and let $K_0=\C_K(N)$.
		\begin{enumerate}[label=\textup{(\alph*)}]
			\item $\D(N)$ and $\D(K)$ are chordal.
			\item $N\times K_0\le X$; hence $K_0=1$ or $(N,K_0)$ satisfy one of \textup{(1)--(3)} of Theorem~\ref{thm:prod}.
			\item If $N$ is nilpotent but not a $p$-group, then $N\cong C_2\times P$ with $P$ an odd $p$-group of exponent $p$ (Proposition~\ref{prop:fam}(b)); the normal subgroup of order $2$ is central in $X$.
		\end{enumerate}
	\end{proposition}
	\begin{proof}
		(a),(b) by Lemma~\ref{lem:sub} and Theorem~\ref{thm:prod}; (c) is Proposition~\ref{prop:fam}(b) applied to $N$.
	\end{proof}
	
	\begin{theorem}[Odd $p$-group kernel, $p'$-complement]\label{thm:cop}
		Let $X=P\rtimes K$ with $P\ne1$ a $p$-group, $p$ an odd prime, and $K\ne1$ a $p'$-group. Then $\D(X)$ is chordal if and only if
		\begin{enumerate}[label=\textup{(\roman*)}]
			\item $\D(K)$ is chordal;
			\item for every $y\in K$, $y\ne1$, either $\C_P(y)=1$, or $|y|=2$ and $\C_P(y)$ has exponent $p$;
			\item $\C_P(t)\cap\C_P(t')=1$ for any two distinct involutions $t,t'$ of $X$.
		\end{enumerate}
	\end{theorem}
	\begin{proof}
		($\Rightarrow$) (i) $K\le X$. (ii) Let $y\in K^\#$, $1\ne a\in\C_P(y)$. Then $|ya|=|y||a|\in\Pset$ with $|y|$ coprime to $p$ and $|a|=p^k>1$; this forces $|y|=2$ and $k=1$. (iii) A non-identity $a\in\C_P(t)\cap\C_P(t')$ may be taken of order $p$, and commutes with two involutions, contradicting (B).
		
		($\Leftarrow$) Since $P$ is a normal Sylow $p$-subgroup and $K$ is a Hall $p'$-subgroup, every $p'$-subgroup of $X$ is conjugate into $K$ (Schur--Zassenhaus, $P$ being soluble). Let $g=g_pg_{p'}$ with commuting parts. If $g_p=1$, $g_{p'}$ is conjugate into $K$ and has order in $\Pset$ by (i). If $g_{p'}=1$, $|g|$ is a power of $p$. Otherwise $g_{p'}=y^x$ with $y\in K^\#$, $x\in X$, and $g_p\in\C_P(y^x)=\C_P(y)^x\ne1$; by (ii) $|y|=2$ and $|g_p|=p$, so $|g|=2p$: (A) holds. For (B) let $a$ have odd prime order. If $a$ is a $p$-element, two commuting involutions would put $\gen a\le\C_P(t)\cap\C_P(t')$, contradicting (iii). If $a$ is a $p'$-element, conjugate $a=y\in K$ of odd prime order: by (ii) $\C_P(y)=1$, so $\C_X(y)$ is a $p'$-group, thus conjugate into $K$, $\C_X(y)^x=\C_X(y^x)\le K$ with $y^x\in K$, and $\C_X(y^x)=\C_K(y^x)$ has at most one involution by (i) and (B) for $K$.
	\end{proof}
	
	\begin{corollary}\label{cor:semi}
		Let $X=N\rtimes K$ with $\gcd(|N|,|K|)=1$ and assume one of the following: \textup{(a)} $N$ is a $2$-group and $K$ has odd order (Theorem~\ref{thm:sol2}); \textup{(b)} $|N|$ is odd and $K$ is a $2$-group (Theorem~\ref{thm:solp}); \textup{(c)} $N$ is an odd $p$-group and $K$ is a $p'$-group (Theorem~\ref{thm:cop}). Then $\D(X)$ is chordal if and only if the conditions of the quoted theorem hold, and in each case $\D(X)$ is a disjoint union of stars centred at involutions. If $X$ is a Frobenius group with kernel $N$ and complement $K$, Theorem~\ref{thm:frob} applies.
	\end{corollary}

	\section{Comparison with the power graph and the enhanced power graph}\label{sec:pe}
	\subsection{Cographs}
	
	\begin{theorem}[Cograph comparison]\label{thm:pe}
		Let $P(G)$ and $\PE(G)$ denote the power graph and the enhanced power graph.
		\begin{enumerate}[label=\textup{(\alph*)}]
			\item[(a)] \textbf{False.} $\D(G)$ cograph does not imply $P(G)$ cograph (e.g.\ $G=C_2\times C_6$).
			\item[(b)] \textbf{False.} $\D(G)$ cograph does not imply $\PE(G)$ cograph (e.g.\ $G=C_6\times C_6$).
			\item[(c)] \textbf{True.} If $P(G)$ is a cograph then $\D(G)$ is a cograph; moreover then $\D(G)$ is a disjoint union of complete bipartite graphs $K_{p-1,q-1}$ ($p\ne q$ primes).
			\item[(d)] \textbf{False.} $\PE(G)$ cograph does not imply $\D(G)$ cograph (e.g.\ $G=C_{12}$).
		\end{enumerate}
	\end{theorem}
	We prove Theorem~\ref{thm:pe}. Recall $P(G)$: $x\sim y$ if and only if one of $x,y$ lies in the cyclic group generated by the other; $\PE(G)$: $x\sim y$ if and only if $\gen{x,y}$ is cyclic. As for $\D$, $P(H)$ is an induced subgraph of $P(G)$ for $H\le G$.
	
	\begin{lemma}\label{lem:Pforb}
		If $G$ has an element of order $n\notin\Aset$ then $P(G)$ has an induced $P_4$.
	\end{lemma}
	\begin{proof}
		As in Lemma~\ref{lem:ord} it suffices to treat $C_{p^2q}$ and $C_{pqr}$, where $P$-adjacency is comparability of the orders under divisibility. In $C_{p^2q}$ take elements of orders $p^2,p,pq,q$: the path $p^2-p-pq-q$ has edges $\{p^2,p\},\{p,pq\},\{pq,q\}$ and non-edges $\{p^2,pq\},\{p^2,q\},\{p,q\}$. In $C_{pqr}$ take orders $p,pq,q,qr$: edges $\{p,pq\},\{pq,q\},\{q,qr\}$, non-edges $\{p,q\},\{p,qr\},\{pq,qr\}$.
	\end{proof}
	
	\begin{lemma}\label{lem:Pp3}
		Let $x,y,z\in G$ have prime orders $p,q,r$ with $q\ne p$, $q\ne r$, $[x,y]=[y,z]=1$ and $\gen x\ne\gen z$. Then $P(G)$ has an induced $P_4$, namely $x-xy-y-yz$.
	\end{lemma}
	\begin{proof}
		$xy$ and $yz$ have orders $pq$, $qr$ and $\gen{xy}=\gen x\times\gen y$, $\gen{yz}=\gen y\times\gen z$. Edges: $x,y\in\gen{xy}$; $y\in\gen{yz}$. Non-edges: $x,y$ (distinct primes); $x\notin\gen{yz}$ (if $p\ne r$ the group $\gen{yz}$ has no subgroup of order $p$; if $p=r$ its subgroup of order $p$ is $\gen z\ne\gen x$) and $yz\notin\gen x$ (order); $xy,yz$: if $xy\in\gen{yz}$ then $x\in\gen{yz}$, impossible; if $yz\in\gen{xy}$ then $z\in\gen{xy}$, so $\gen z=\gen x$ or $\gen z=\gen y$, both excluded.
	\end{proof}
	
	\begin{proof}[Proof of Theorem~\ref{thm:pe}(c)]
		Let $P(G)$ be a cograph. By Lemma~\ref{lem:Pforb} all element orders lie in $\Aset$, so Lemma~\ref{lem:struct} applies. If $x,z$ are prime-order elements with a common neighbour $y$ in $\G(G)$ then $\gen x=\gen z$ by Lemma~\ref{lem:Pp3}, hence $N(x)=N(z)$ ($x,z$ commute with the same elements and have the same order). Theorem~\ref{thm:cocrit} gives that $\D(G)$ is a cograph. More precisely, every prime-order subgroup has all its $\G$-neighbours inside one prime-order subgroup, so each non-trivial component of $\G$ consists of two subgroups $\gen x,\gen y$ of orders $p\ne q$ and $\D(G)$ restricted to it is $K_{p-1,q-1}$.
	\end{proof}
	
	\begin{proof}[Proof of (a), (b), (d)]
		(a) Let $G=\gen e\times\gen a\cong C_2\times C_6$. By Theorem~\ref{thm:nil}, $\D(G)=K_{3,2}$ (Sylow $2$-subgroup $C_2^2$, Sylow $3$-subgroup $C_3$), a cograph. But $e-ea^2-a^2-a$ is an induced path of $P(G)$: $e=(ea^2)^3$, $a^2=((ea^2)^2)^2$, $a^2\in\gen a$; and $e\notin\gen{a^2}$, $e\notin\gen a$ (the involution of $\gen a$ is $a^3\ne e$), $\gen{ea^2}\ne\gen a$ (distinct subgroups of order $6$), so there are no further edges.
		(b) Let $G=V\times W$, $V=\{0,e,e',e+e'\}\cong C_2^2$, $W\cong C_3^2$, and $f,f'\in W$ generate distinct subgroups of order $3$; $G\cong C_6\times C_6$ has $\D(G)=K_{3,8}$ (Theorem~\ref{thm:nil}). In $\PE(G)$ ($x\sim y$ if and only if $\gen{x,y}$ is cyclic) the path $x_1=(e,0)$, $x_2=(0,f)$, $x_3=(e',0)$, $x_4=(e',f')$ is induced: $\gen{x_1,x_2}\cong C_6$, $\gen{x_2,x_3}\cong C_6$, $x_3\in\gen{x_4}$; while $\gen{x_1,x_3}\cong C_2^2$, $\gen{x_1,x_4}\supseteq\{e,e'\}$ and $\gen{x_2,x_4}\supseteq\{f,f'\}$ are not cyclic.
		(d) In a cyclic group any two elements generate a cyclic group, so $\PE(C_{12})$ is complete, a cograph; $\D(C_{12})$ has an induced $P_4$ by Lemma~\ref{lem:ord}.
	\end{proof}
	\begin{remark}
		(c) is not an equivalence by (a). A GAP computation for all groups of order $\le96$ found no counterexample to (c) and many to (a),(b),(d) (smallest orders $12$ ($C_2\times C_6$), $24$ ($C_2\times(C_3\rtimes C_4)$) and $12$ ($C_{12}$), respectively).
	\end{remark}
	
	\subsection{Chordal graphs: lifting from $\D(G)$ to $\PE(G)$ and $P(G)$}\label{sec:lift}
	
	In this subsection we show that chordality of $\D(G)$ forces chordality of both the enhanced power graph and the power graph. Throughout, $\PE(G)$ and $P(G)$ denote these graphs on the vertex set $G$ (with the identity). The identity is adjacent to every other vertex in both graphs, and a dominating vertex lies on no induced cycle of length $\ge4$; hence $\PE(G)$ (respectively $P(G)$) is chordal if and only if $\Lambda_E:=\PE(G)-\{1\}$ (respectively $\Lambda_P:=P(G)-\{1\}$) is chordal.
	
	A vertex $v$ of a graph is \emph{simplicial} if its closed neighbourhood $N[v]$ is a clique. A \emph{perfect elimination ordering} (PEO) of a graph is an ordering $v_1,\dots,v_n$ of its vertices such that each $v_i$ is simplicial in the subgraph induced on $\{v_i,\dots,v_n\}$.
	
	\begin{lemma}\label{lem:peo}
		A graph with a perfect elimination ordering is chordal.
	\end{lemma}
	\begin{proof}
		Let $Z$ be an induced cycle of length $\ge4$ and let $v_i$ be its vertex that comes first in the ordering. Both neighbours of $v_i$ on $Z$ come later, so they lie in $N[v_i]$ in the subgraph induced on $\{v_i,\dots,v_n\}$ and are therefore adjacent. This is a chord of $Z$, a contradiction.
	\end{proof}
	
	\begin{theorem}\label{thm:lift}
		Let $G$ be a finite group. If $\D(G)$ is chordal, then $\PE(G)$ and $P(G)$ are chordal.
	\end{theorem}
	
	\begin{proof}
		By Theorem~\ref{thm:crit2}, (A) and (B) hold. We call a non-identity element $x$ \emph{mixed} if $|x|=2p$ with $p$ an odd prime, \emph{prime} if $|x|$ is a prime, and \emph{deep} if $|x|=q^m$ with $q$ prime and $m\ge2$. By (A) every non-identity element is of exactly one of these three kinds. We record four facts.
		
		\begin{enumerate}[label=(F\arabic*)]
			\item In a cyclic group of prime-power order any two elements are comparable (one lies in the cyclic group generated by the other); in particular its non-identity elements form a clique in $\Lambda_P$ and in $\Lambda_E$. Likewise the non-identity elements of any cyclic subgroup form a clique in $\Lambda_E$.
			\item If $x$ is mixed and $C$ is a cyclic subgroup containing $x$, then $C=\gen x$. (By (A), $|C|\in\Pset$ is a multiple of $2p$, so $|C|=2p$.)
			\item If $z$ is deep of order $q^m$ and $C$ is a cyclic subgroup containing $z$, then $C$ is a $q$-group. (By (A), $|C|\in\Pset$ is a multiple of $q^m$ with $m\ge2$, which is not of the form $2p$.)
			\item If $a$ has odd prime order $p$, then $a$ lies in at most one cyclic subgroup of order $2p$. (If $a\in\gen x\cap\gen{x'}$ with $|x|=|x'|=2p$, the involutions $x^p,x'^p$ commute with $a$, so are equal by (B); then $\gen x=\gen{x^p,a}=\gen{x'}$.)
		\end{enumerate}
		
		\medskip\noindent\emph{The graph $\Lambda_E$.} Order the vertices as follows: (1) the mixed elements, in any order; (2) the deep elements, by non-increasing order; (3) the prime elements of odd order, in any order; (4) the involutions. We check that each vertex is simplicial in the graph induced on itself and the later vertices.
		
		\emph{(1) $x$ mixed.} If $w\sim_E x$ then $\gen{x,w}$ is cyclic and contains $x$, so equals $\gen x$ by (F2): $w\in\gen x$. Thus $N[x]\subseteq\gen x$, a clique by (F1).
		
		\emph{(2) $z$ deep of order $q^m$, of maximal order among the deep elements not yet eliminated.} If $w\sim_E z$ then $\gen{z,w}$ is a cyclic $q$-group by (F3), so $w\in\gen z$ or $z\in\gen w$. In the second case $|w|\ge|z|$ and $w$ is deep; $w$ is still present only if $|w|\le|z|$ by the choice of $z$, so $|w|=|z|$ and $\gen w=\gen z$, i.e.\ $w\in\gen z$ anyway. So $N[z]\subseteq\gen z$, a clique by (F1).
		
		\emph{(3) $a$ of odd prime order $p$.} Mixed and deep elements are gone. If $w\sim_E a$ then $\gen{a,w}$ is cyclic of order $p^k$ or $2p$ (it lies in $\Pset$ and is a multiple of $p$). If it is a $p$-group and $w$ is still present, then $w$ has order $p$ (deep elements are gone) and so $\gen w=\gen a$, the unique subgroup of order $p$ of that cyclic $p$-group. If $|\gen{a,w}|=2p$, then $\gen{a,w}$ is the unique cyclic subgroup $C$ of order $2p$ containing $a$ (F4). In every case $w\in C$ (or $w\in\gen a$ if no such $C$ exists). Hence $N[a]\subseteq C$ (respectively $\gen a$), a clique by (F1).
		
		\emph{(4)} The remaining vertices are involutions; two distinct involutions do not generate a cyclic group, so they are isolated.
		
		By Lemma~\ref{lem:peo}, $\Lambda_E$ is chordal; hence so is $\PE(G)$.
		
		\medskip\noindent\emph{The graph $\Lambda_P$.} Order the vertices as follows: (1) the deep elements, by non-increasing order; (2) the prime elements of odd order; (3) the mixed elements; (4) the involutions.
		
		\emph{(1) $z$ deep of order $q^m$, of maximal order among the deep elements not yet eliminated.} If $w\sim_P z$ then $w\in\gen z$ or $z\in\gen w$; in the second case $\gen w$ is a $q$-group by (F3), and as in the previous paragraph $\gen w=\gen z$. So $N[z]\subseteq\gen z$, a clique in $\Lambda_P$ by (F1).
		
		\emph{(2) $a$ of odd prime order $p$.} Deep elements are gone. If $w\sim_P a$ then $w\in\gen a$ or $a\in\gen w$. In the second case $|w|\in\Pset$ is a multiple of $p$, so $|w|=p^k$ or $2p$; $k\ge2$ means $w$ is deep and gone; $|w|=p$ gives $\gen w=\gen a$; and $|w|=2p$ means $\gen w=C$, the unique cyclic subgroup of order $2p$ containing $a$ (F4). Hence $N[a]\subseteq\gen a\cup\{\text{generators of }C\}$. Any two elements of $\gen a\setminus1$ generate the same subgroup; any two generators of $C$ generate $C$; and every element of $\gen a$ is a power of every generator of $C$. So $N[a]$ is a clique.
		
		\emph{(3) $x$ mixed.} Prime and deep elements are gone. If $w\sim_P x$, then $w\in\gen x$ or $x\in\gen w$; in the second case $\gen w=\gen x$ by (F2). Hence $N[x]\subseteq\{x^p\}\cup\{\text{generators of }\gen x\}$, where $x^p$ is the involution of $\gen x$; this is a clique since $x^p$ is a power of every generator.
		
		\emph{(4)} The remaining vertices are involutions; distinct involutions are incomparable, so they are isolated.
		
		By Lemma~\ref{lem:peo}, $\Lambda_P$ is chordal; hence so is $P(G)$.
	\end{proof}
	
	\begin{remark}\label{rem:lift}
		(i) Neither converse holds. $\PE(C_n)$ is complete for every $n$, so chordal, while $\D(C_{15})$ contains an induced $C_4$ (Lemma~\ref{lem:cyc}); $P(C_{15})$ is also chordal (the generators of $C_{15}$ are dominating, and the remaining vertices form two disjoint cliques). Similarly $\PE(\Alt(7))$ is chordal while $\D(\Alt(7))$ is not. (ii) For EPPO groups $\D(G)=\emptyset$, so the theorem shows that $P(G)=\PE(G)$ is chordal for every EPPO group (it is in fact a trivially perfect graph). (iii) Only (A) and (B) are used, so the theorem says that these two conditions on element orders and centralizers of elements of odd prime order imply chordality of both graphs. (iv) We check Theorem~\ref{thm:lift} by GAP: $\PE(G)$ and $P(G)$ are chordal for all $128$ groups of non-prime-power order $\le120$ with chordal $\D(G)$ (the prime-power orders are covered by the theorem, since EPPO groups satisfy (A) and (B)); no counterexample is found. The chordality of $\PE(\Alt(7))$ is verified by GAP.
	\end{remark}
	
	\begin{remark}
		For the enhanced power graph itself, Ma, Zahirovi\'c, Lv and She~\cite{mzls} classify the nilpotent groups with chordal or cograph $\PE(G)$, and Bubboloni, Fumagalli and Praeger~\cite{bfp} prove that a cograph $\PE(G)$ is always chordal and classify the finite nonabelian simple groups with cograph $\PE(G)$. These results concern $\PE(G)$ alone and complement Theorems~\ref{thm:pe} and~\ref{thm:lift}, which relate $\PE(G)$ and $P(G)$ to $\D(G)$. We verify (using GAP) that $\PE(\Alt(7))$ is chordal (Remark~\ref{rem:lift}); we do not compare this with~\cite{bfp}.
	\end{remark}
	
	\section{Finite simple groups}\label{sec:simple}
	
	By the classification, a finite simple group is cyclic of prime order, alternating, of Lie type, or sporadic. We determine for each of these when $\D(S)$ is a cograph and when it is chordal. By Proposition~\ref{prop:chordal} it suffices, for most families, to prove that $\D(S)$ is not a cograph; only $\Alt(7)$, $\PSL_2(q)$ and $\Sz(q)$ require a separate argument for chordality. Besides the lemmas of Section~\ref{sec:prelim}, we use the following consequence of Lemma~\ref{lem:sub}: if $H\le G$ and $\D(H)$ is not a cograph, then neither is $\D(G)$; and if $N\trianglelefteq G$ and $H\le G$ with $H\cap N=1$, then $H$ embeds in $G/N$, so $\D(G/N)$ is not a cograph if $\D(H)$ is not.
	
	\subsection{Alternating and symmetric groups}
	
	\begin{proposition}\label{prop:alt}
		$\D(\Sym_n)$ is a cograph if and only if $n\le5$; $\D(\Alt_n)$ is a cograph if and only if $n\le7$ \textup{(}due to Parveen, Kumar and Panda~\cite{pkp}; a proof is included for completeness\textup{)}.
	\end{proposition}
	\begin{proof}
		$\Sym_3,\Sym_4,\Alt_5,\Alt_6$ are EPPO. $\Sym_5$: orders $\le6$; the graph $\G$ consists of components $\{\gen{(abc)}^\#\}\cup\{(de)\}$ ($\C((abc))=\gen{(abc)}\times\gen{(de)}$, $\C((de))=\gen{(de)}\times\Sym_3$), while $(ab)(cd)$ has centralizer $D_8$ and $5$-cycles have centralizer $C_5$; so $\D(\Sym_5)$ is a union of stars $K_{1,2}$.
		$\Alt_7$: orders $1,\dots,7$ (in $\Aset$). A $5$- or $7$-cycle has centralizer $C_5$, $C_7$. A $3$-element of type $3^2$ has centralizer $C_3\times C_3$ (the involution $(14)(25)(36)$ is odd). A $3$-cycle $y=(567)$ has $\C_{\Alt_7}(y)=\gen y\times\Alt_4$, whose three involutions have fixed-point set $\{5,6,7\}$; conversely an involution $(12)(34)$ has $3$-elements in its centralizer $(D_8\times\Sym_3)\cap\Alt_7$ only in $\Sym_3$ on its fixed points. So $\G(\Alt_7)$ is a disjoint union of copies of $K_{2,3}$ (two generators of $\gen y$ and three involutions): a cograph.
		$\Sym_6$: $(45)-(123)-(56)-(234)$ is an induced path: the three consecutive pairs have disjoint supports and so commute (orders $2,3$ resp.\ $3,2$ resp.\ $2,3$); $(45),(56)$ generate $\Sym_3$, $(123),(234)$ generate $\Alt_4$, and $(45),(234)$ do not commute. $\Alt_8$: $(367)-(12)(45)-(678)-(23)(45)$ is an induced path (edges disjoint supports; $(367),(23)(45)$ do not commute; $(367),(678)$ non-cyclic; $(12)(45),(23)(45)$ non-cyclic). By Lemma~\ref{lem:sub}, $\Sym_n\ge\Sym_6$ ($n\ge6$) and $\Alt_n\ge\Alt_8$ ($n\ge8$) fail.
	\end{proof}
	
	\begin{proposition}\label{prop:alt7}
		$\D(\Alt(7))$ is a cograph but is not chordal \textup{(}cf.~\cite{pkp}\textup{)}. Hence $\D(\Alt(n))$ is chordal if and only if $n\le6$, and the groups $\Alt(n)$, $n\ge7$, have non-chordal $\D$.
	\end{proposition}
	\begin{proof}
		By Proposition~\ref{prop:alt}, $\D(\Alt(7))$ is a cograph. The elements $x=(123)$, $y_1=(45)(67)$, $y_2=(46)(57)$ lie in $\Alt(7)$; $x$ commutes with $y_1,y_2$, $|x|=3$, $|y_i|=2$, and $\gen{y_1,y_2}\cong C_2^2$ is not cyclic. So $\C(x)$ contains at least three involutions, condition (B) fails, and Lemma~\ref{lem:twin} gives the induced $C_4$ $\big((123),(45)(67),(132),(46)(57)\big)$. For $n\ge8$ and for $\Sym(6)$ use Proposition~\ref{prop:alt} and Proposition~\ref{prop:chordal}.
	\end{proof}
	
	\subsection{$\PSL_2(q)$ and the Suzuki groups}
	
	\begin{lemma}\label{lem:psl2arith}
		Let $q\ge4$ be a prime power. Then both $(q-1)/\gcd(2,q-1)$ and $(q+1)/\gcd(2,q-1)$ are prime powers if and only if $q\in\{4,5,7,8,9,17\}$.
	\end{lemma}
	\begin{proof}
		We use Mih\u ailescu's theorem: the only solution of $a^u-b^v=1$ in integers $a,b>0$, $u,v\ge2$, is $3^2-2^3=1$.
		
		\emph{$q$ even.} $q-1,q+1$ are consecutive odd numbers, one divisible by $3$, hence a power of $3$. If $2^f-1=3^k$ ($k\ge1$): $k$ odd gives $2^f=3^k+1\equiv4\pmod8$, so $f=2$; $k$ even gives $2^f\equiv2\pmod 8$, so $f=1$, excluded. If $2^f+1=3^k$: $k$ odd gives $2^f\equiv2\pmod4$, $f=1$ excluded; $k$ even gives $(3^{k/2}-1)(3^{k/2}+1)=2^f$, so these factors are $2,4$, $k=2$, $f=3$. So $q=4$ ($q+1=5$) or $q=8$ ($q-1=7$), both fine.
		
		\emph{$q$ odd.} Put $a=(q-1)/2$. One of $a,a+1$ is even, hence a power $2^t$ ($t\ge1$) and the other is an odd prime power $p^b$.
		
		Case A: $a=2^t$, $a+1=p^b$, so $q=2^{t+1}+1$ and $2^t+1=p^b$. Write $q=s^k$. If $k\ge2$, Mih\u ailescu gives $q=9$. If $k=1$, $q$ is a Fermat prime and $t+1=2^j$. If $t\ge2$ then $t$ is odd and $3\mid2^t+1$, so $2^t+1=3^b$; $b\ge2$ by size, and $3^b-2^t=1$ gives $(b,t)=(2,3)$ by Mih\u ailescu, so $q=17$; if $t=1$ then $q=5$.
		
		Case B: $a+1=2^t$, $a=p^b$, so $q=2^{t+1}-1$ and $2^t-1=p^b$ with $t\ge2$. If $q=s^k$ with $k\ge2$ then $2^{t+1}-s^k=1$ contradicts Mih\u ailescu; so $q$ is a (Mersenne) prime, $t+1$ is prime. Likewise $b=1$, so $2^t-1$ is prime and $t$ is prime. Two consecutive primes $t,t+1$ force $t=2$, $q=7$.
		
		Conversely $q=4,5,7,8,9,17$ give the pairs $(3,5)$, $(2,3)$, $(3,4)$, $(7,9)$, $(4,5)$, $(8,9)$, all prime powers.
	\end{proof}
	
	\paragraph{$\PSL_2(q)$.} We use the standard facts (Dickson; \cite[Ch.~II]{Huppert}, \cite[\S3.3]{Wilson}): for $G=\PSL_2(q)$, $q=p^f\ge4$, a Sylow $p$-subgroup $A$ is elementary abelian of order $q$ with $\C(a)=A$ for $a\in A^\#$; every $p'$-element lies in a cyclic torus of order $(q\pm1)/\gcd(2,q-1)$, which is the centralizer of each of its elements of order $>2$; for $q$ odd the centralizer of an involution $z$ is dihedral of order $q-\varepsilon$ ($q\equiv\varepsilon\pmod 4$) whose rotation subgroup is a torus $R$ of even order $m=(q-\varepsilon)/2$.
	
	\begin{lemma}\label{lem:uniq}
		Every $u\in\PSL_2(q)$, $u\ne1$, lies in a unique maximal cyclic subgroup $M(u)$, and the maximal cyclic subgroups are the subgroups of order $p$ and the tori.
	\end{lemma}
	\begin{proof}
		If $u\in A$: a cyclic subgroup containing $u$ lies in $\C(u)=A$, an elementary abelian $p$-group, so it is $\langle u\rangle$. If $|u|>2$ and $p\nmid|u|$: a cyclic subgroup containing $u$ lies in $\C(u)=T$, so $M(u)=T$. If $u=z$ is an involution and $q$ is odd: a cyclic subgroup containing $z$ lies in $\C(z)=D$ (dihedral); it is generated by an element $h$ with $z\in\langle h\rangle$; a reflection $h$ has order $2$ and is different from $z$ (the central involution lies in $R$), so $h\in R$; hence every cyclic subgroup containing $z$ is contained in $R$ and $M(z)=R$ (for $q=5$, $R=\langle z\rangle$). If $q$ is even every involution lies in $A$.
	\end{proof}
	
	\begin{proposition}\label{prop:psl2}
		Let $q\ge4$ and $d=\gcd(2,q-1)$. Then $\D(\PSL_2(q))$ is the disjoint union, over the maximal cyclic subgroups $M$, of the graphs $\D(M)$ \textup{(}the identity being isolated\textup{)}. Consequently:
		\begin{enumerate}[label=\textup{(\alph*)}]
			\item $\D(\PSL_2(q))$ is a cograph if and only if $(q-1)/d\in\Aset$ and $(q+1)/d\in\Aset$; its non-trivial components are then the graphs $K_{r-1,s-1}$, one for each maximal cyclic subgroup of order $rs$ with $r\ne s$ primes.
			\item $\D(\PSL_2(q))$ is chordal if and only if $(q-1)/d\in\Pset$ and $(q+1)/d\in\Pset$. For $q$ even this means $q\in\{4,8\}$; for $q$ odd it is the condition
			\[
			\tfrac{q-1}{2}\in\Pset\quad\text{and}\quad\tfrac{q+1}{2}\in\Pset,\tag{$\star$}
			\]
			and then each non-trivial component is a star $K_{1,r-1}$ with $r$ an odd prime $(|M|=2r)$.
			\item $\D(\PSL_2(q))=\emptyset$ if and only if $q\in\{4,5,7,8,9,17\}$.
		\end{enumerate}
	\end{proposition}
	\begin{proof}
		If $u\sD v$ then $\gen{u,v}$ is cyclic, hence contained in a maximal cyclic subgroup, which equals $M(u)=M(v)$ by Lemma~\ref{lem:uniq}; no edges join distinct $M$'s, and $\D(M)$ is an induced subgraph. A graph is chordal (a cograph) if and only if each component is, so $\D(G)$ is chordal (a cograph) if and only if every $\D(M)$ is, if and only if (Lemmas~\ref{lem:cyc}, \ref{lem:cyc-co}) every maximal cyclic subgroup has order in $\Pset\cup\{1\}$ (respectively in $\Aset$). The subgroups of order $p$ qualify, and both tori orders $(q\pm1)/d$ occur, giving the stated conditions. For $q$ even $q\pm1$ are odd and $\Pset$ contains no odd number that is not a prime power, so $q-1$ and $q+1$ have to be prime powers, that is, $q\in\{4,8\}$ (Lemma~\ref{lem:psl2arith}). The components are described by Lemmas~\ref{lem:cyc} and~\ref{lem:cyc-co}. Finally $\D=\emptyset$ if and only if all $|M|$ are prime powers, i.e.\ if and only if both tori orders are prime powers, which by Lemma~\ref{lem:psl2arith} means $q\in\{4,5,7,8,9,17\}$.
	\end{proof}
	
	\begin{remark}
		$\D(\PSL_2(q))$ is non-empty exactly when some $(q\pm1)/d$ is not a prime power, e.g.\ $\PSL_2(11)$ ($5,6$), $\PSL_2(16)$ ($15,17$), $\PSL_2(27)$ ($13,14$), $\PSL_2(128)$ ($127,129$). We verify the criterion by GAP \cite{gap} for $q\le67$: $\D$ is a cograph for $q=4,5,7,8,9,11,13,16,17,19,27,29,31,32,43,53,67$, and not for $q=23,25,37,41,47,49,59,61,64$. The prime powers $q<20000$ satisfying $(\star)$ are listed in Proposition~\ref{prop:star}, and those with $(q\pm1)/d\in\Aset$ are $64$ in number. Whether either set is infinite is a number-theoretic question that we do not address.
	\end{remark}

	\begin{proposition}\label{prop:star}
		Let $q$ be an odd prime power, $q\notin\{5,7,9,17\}$. Then $q$ satisfies $(\star)$ if and only if $q\in\{11,13\}$ or one of the following holds, where $r$ denotes an odd prime.
		\begin{enumerate}[label=\textup{(\roman*)}]
			\item $q=3^k$ with $r=(q+1)/4$ prime and $(q-1)/2$ a prime power \textup{(}$q=27,243,2187$ for $q<20000$\textup{)}.
			\item $q=2\cdot3^k-1$ is a prime power and $r=(3^k-1)/2$ is prime \textup{(}$q=53,4373$ for $q<20000$\textup{)}.
			\item $q=2\cdot3^k+1$ is a prime power and $r=(3^k+1)/2$ is prime \textup{(}$q=19,163$ for $q<20000$\textup{)}.
		\end{enumerate}
		In particular the prime powers $q<20000$ satisfying $(\star)$ are $q=11,13,19,27,53,163,243,2187,4373$.
	\end{proposition}
	\begin{proof}
		Let $a=(q-1)/2$, so $(\star)$ says $a,a+1\in\Pset$. If the even one of $a,a+1$ are a power of $2$, both be prime powers and $q\in\{5,7,9,17\}$ by Lemma~\ref{lem:psl2arith}. Hence the even one equals $2r$ with $r$ an odd prime, and the odd one is a prime power $2r+\varepsilon$, where $\varepsilon=-1$ if $a+1=2r$ and $\varepsilon=+1$ if $a=2r$; in both cases $q=4r+\varepsilon$. If $r=3$ then $q=11$ or $13$. Let $r\ne3$. Then $r\equiv\pm1\pmod3$, and exactly one of $2r+\varepsilon$ and $q=4r+\varepsilon$ is divisible by $3$: indeed, for $r\equiv-\varepsilon$ we have $q\equiv0$ and $2r+\varepsilon\equiv-\varepsilon\not\equiv0$, and for $r\equiv\varepsilon$ we have $2r+\varepsilon\equiv0$ and $q\equiv2\varepsilon\not\equiv0\pmod3$. Since both are prime powers, the one divisible by $3$ is a power of $3$.
		
		If $q=3^k$ then $r=(q-\varepsilon)/4$; if $\varepsilon=+1$ then $k$ is even (as $q\equiv1\pmod4$) and $r=\frac{3^{k/2}-1}{2}\cdot\frac{3^{k/2}+1}{2}$ is a product of two consecutive integers, which is prime only for $r=2$, excluded. So $\varepsilon=-1$, $r=(q+1)/4$ and $(q-1)/2=2r-1$ is a prime power: case (i). If $2r+\varepsilon=3^k$, then $q=2\cdot3^k-\varepsilon$ and $r=(3^k-\varepsilon)/2$: for $\varepsilon=+1$ this is (ii), and for $\varepsilon=-1$ it is (iii). Conversely, in each of (i)--(iii) the pair $\{(q-1)/2,(q+1)/2\}$ consists of a prime power and $2r$ with $r$ an odd prime, so $(\star)$ holds. The values below $20000$ are found by direct enumeration of the three families (together with a direct check of all prime powers $q<20000$, which gives the same list).
	\end{proof}
	
	\begin{table}[ht]
		\centering\small
		\begin{tabular}{@{}llll@{}}
			\toprule
			$q$ & $(q-1)/d,\ (q+1)/d$ & $\D$ cograph? & $\D$ chordal?\\
			\midrule
			11 & $5,\ 6$ & yes & yes (non-empty)\\
			13 & $6,\ 7$ & yes & yes (non-empty)\\
			16 & $15,\ 17$ & yes & no\\
			19 & $9,\ 10$ & yes & yes (non-empty)\\
			23 & $11,\ 12$ & no ($12\notin\Aset$) & no\\
			25 & $12,\ 13$ & no & no\\
			27 & $13,\ 14$ & yes & yes (non-empty)\\
			29 & $14,\ 15$ & yes & no ($15\notin\Pset$)\\
			31 & $15,\ 16$ & yes & no ($15\notin\Pset$)\\
			53 & $26,\ 27$ & yes & yes (non-empty)\\
			163 & $81,\ 82$ & yes & yes (non-empty)\\
			\bottomrule
		\end{tabular}
		\caption{Examples for $\PSL_2(q)$.}\label{tab:psl2}
	\end{table}
	
	\paragraph{Suzuki groups.} For $G=\Sz(q)$, $q=2^{2n+1}\ge8$, $r=\sqrt{2q}$ we use (Suzuki \cite{suzuki}; \cite[Ch.~XI]{HB}): a Sylow $2$-subgroup $P$ has exponent $4$, $Z(P)=\Omega_1(P)$ contains all involutions, $\C(z)=P$ for every involution $z$; elements of odd order have cyclic centralizers (tori of orders $q-1$, $q\pm r+1$, pairwise intersecting trivially); the order of every element is $2$, $4$ or a divisor of $q-1$, $q\pm r+1$ (all odd).
	
	\begin{proposition}\label{prop:sz}
		Let $q=2^{2n+1}\ge8$ and $r=\sqrt{2q}$. Then $\D(\Sz(q))$ is the disjoint union of the graphs $\D(T)$ over the tori $T$, whose orders $q-1$, $q+r+1$, $q-r+1$ are odd.
		\begin{enumerate}[label=\textup{(\alph*)}]
			\item $\D(\Sz(q))$ is a cograph if and only if $q-1$, $q+r+1$, $q-r+1\in\Aset$; its non-trivial components are then the graphs $K_{a-1,b-1}$, one for each torus $T$ with $|T|=ab$, $a\ne b$ primes. This holds for $q=8,32,128,512,2048,8192,131072$ among $q\le2^{63}$.
			\item $\D(\Sz(q))$ is chordal if and only if $q-1$, $q+r+1$, $q-r+1$ are prime powers, i.e.\ if and only if  $\Sz(q)$ is EPPO, and then $\D(\Sz(q))=\emptyset$. This holds for $q=8$ ($7,5,13$) and $q=32$ ($31,41,25$) and for no other $q$.
		\end{enumerate}
	\end{proposition}
	\begin{proof}
		If $u\sD v$, then $\gen{u,v}$ is cyclic. If it contains an element of odd order $\ne1$, then $v\in\C(u')=T$ for that element, so $\gen{u,v}\le T$; otherwise it is a $2$-group, where the subgroups form a chain, so $u,v$ are comparable. Hence $\D$ is the disjoint union of the $\D(T)$, and each $|T|$ is odd. By Lemma~\ref{lem:cyc-co}, $\D(T)$ is a cograph if and only if $|T|\in\Aset$, which gives (a). By Lemma~\ref{lem:cyc}, $\D(T)$ is chordal if and only if $|T|\in\Pset\cup\{1\}$, and an odd number lies in $\Pset$ if and only if it is a prime power; if all three are prime powers then every element has prime-power order, $\Sz(q)$ is EPPO and $\D=\emptyset$. That this happens only for $q=8,32$ follows from the classification of simple EPPO groups (Higman, Suzuki, Brandl~\cite{Higman,Brandl}); we also check(by GAP) that for $n\le25$ ($q\le2^{51}$) the three numbers are all prime powers only for $q=8,32$. The list in (a) is found by GAP for $2n+1\le63$.
	\end{proof}
	
	\subsection{$\SL_3(q)$, $\PSL_3(q)$ and $\PSL_n(q)$}
	
	\begin{proposition}\label{prop:sl3}
		$\D(\SL_3(q))$ is a cograph if and only if $q=2$. $\D(\PSL_3(q))$ is a cograph if and only if $q\in\{2,4\}$.
	\end{proposition}
	\begin{proof}
		\emph{$\SL_3(q)$.} Let $M=\{\operatorname{diag}(A,\det A^{-1}):A\in\GL_2(q)\}\cong\GL_2(q)$, let $u'\in M$ be the image of a transvection (order $p$) and put $s_\lambda=\operatorname{diag}(\lambda,\lambda,\lambda^{-2})$, $\lambda\in\mathbb F_q^*$, which commutes with $u'$. The element $u's_\lambda$ has order $p\cdot\operatorname{ord}\lambda$; by Lemma~\ref{lem:ord} every divisor $m>1$ of $q-1$ is prime, so $q=2$ or $q-1$ is prime. A generator $g$ of $\mathbb F_{q^2}^*\subset\GL_2(q)$ gives $\operatorname{diag}(g,\det g^{-1})$ of order $q^2-1=(q-1)(q+1)\in\Aset$: for $q$ even, $q-1=1$ or $q\pm1$ are both (odd) primes, so $q\in\{2,4\}$; for $q$ odd, $q=3$. For $q=4$: a regular unipotent element has order $4$ and the centre has order $3$, giving order $12$. For $q=3$: take $t=\operatorname{diag}(-1,-1,1)$, $u_1=I+E_{12}$, $u_2=I+E_{21}$, $t'=\left(\begin{smallmatrix}-1&0&0\\0&-1&0\\0&1&1\end{smallmatrix}\right)$ over $\mathbb F_3$. Then $t,t'$ are involutions, $u_1,u_2$ have order $3$, $[t,u_1]=[t,u_2]=[t',u_1]=1$ and $[t',u_2]\ne1$ (direct check), so $u_2-t-u_1-t'$ is an induced $P_4$. $\SL_3(2)\cong\PSL_2(7)$ is EPPO.
		
		\emph{$\PSL_3(q)$.} If $3\nmid q-1$ then $\PSL_3(q)=\SL_3(q)$ and the above applies: $\D$ is a cograph if and only if $q=2$. Let $3\mid q-1$ and suppose $q-1$ has a prime divisor $\ell\ne3$. Let $\omega,\lambda\in\mathbb F_q^*$ have orders $3,\ell$ and put (images in $\PSL_3(q)$)
		\[u=I+E_{12},\quad s=\operatorname{diag}(\lambda,\lambda,\lambda^{-2}),\quad z=\operatorname{diag}(1,\omega,\omega^{-1}),\quad s''=\operatorname{diag}(\lambda,1,\lambda^{-1}).\]
		$s,s''$ have order $\ell$ and $z$ has order $3$ (non-scalar since $\ell\ne3$ resp.\ $\omega\ne1$), $u$ has order $p\notin\{\ell,3\}$ (as $p\nmid q-1$). Diagonal matrices commute, $u$ commutes with $s$ (scalar on the first two coordinates), while $zuz^{-1}u^{-1}=I+(\omega^{-1}-1)E_{12}$ and $s''us''^{-1}u^{-1}=I+(\lambda-1)E_{12}$ are non-scalar, so $u$ commutes neither with $z$ nor with $s''$ in $\PSL_3(q)$. $\gen s\ne\gen{s''}$ (for every $k$, $s''s^{-k}=\operatorname{diag}(\lambda^{1-k},\lambda^{-k},\lambda^{2k-1})$ is non-scalar, because $\lambda\ne1$ makes its first two entries differ). Thus $u-s-z-s''$ is an induced $P_4$ (consecutive pairs commute with different prime orders; non-edges: $u,z$; $u,s''$; $s,s''$ two distinct subgroups of order $\ell$). Hence $q-1=3^a$ with $a\ge1$. Then $q$ is even (otherwise $q-1$ is even), say $q=2^f$, and $2^f-1=3^a$; for $f\ge3$ the left side is $\equiv7\pmod 8$ while $3^a\equiv1,3\pmod 8$, so $f=2$ and $q=4$. $\PSL_3(4)$ has element orders $1,2,3,4,5,7$, so $\D$ is edgeless.
	\end{proof}
	
	\begin{corollary}\label{cor:psln}
		For $n\ge4$, $\D(\PSL_n(q))$ is not a cograph.
	\end{corollary}
	\begin{proof}
		$\SL_3(q)$ embeds in $\PSL_n(q)$ via $g\mapsto\operatorname{diag}(g,I_{n-3})$ (no scalars involved), so $q=2$ is forced (Prop.~\ref{prop:sl3}, Lemma~\ref{lem:sub}). $\PSL_4(2)\cong\Alt_8$ fails (Prop.~\ref{prop:alt}), and $\PSL_n(2)\ge\PSL_4(2)$ for $n\ge4$ by the same block embedding.
	\end{proof}
	
	\subsection{Unitary groups}
	
	\begin{lemma}\label{lem:u34}
		$\D(\PSU_3(4))$ is not a cograph.
	\end{lemma}
	\begin{proof}
		Let $G=\PSU_3(4)=\SU_3(4)$, $|G|=62400$. From the ATLAS (checked with GAP's character table library): the element orders are $1,2,3,4,5,10,13,15$ (no element of order $6$); there is one class $2A$ of involutions with $|\C(2A)|=320$, one class $3A$ with $|\C(3A)|=15$, and four classes $5A$--$5D$ of size $208$ with centralizer order $300$ (further classes of elements of order $5$ have centralizer order $25$). Let $y=\operatorname{diag}(\lambda,\lambda,\lambda^{-2})$ with $\lambda\in\mu_5\subset\mathbb F_{16}^*$ of order $5$; then $\C(y)\cong\GU_2(4)\cong C_5\times\SL_2(4)\cong C_5\times\Alt_5$ has order $300$, with $\gen y=C_5$ the centre factor. Choose an involution $t$ and an element $c$ of order $3$ in the $\Alt_5$ factor; they do not commute ($G$ has no element of order $6$). Counting pairs (element of order $5$ in $5A$--$5D$, commuting involution): $4\cdot208$ elements, each with $15$ involutions in its centralizer $C_5\times\Alt_5$, and there are $62400/320=195$ involutions; so each involution commutes with $4\cdot208\cdot15/195=64>4$ elements of order $5$ from these classes. Hence there is $y'$ of order $5$ commuting with $t$ and $y'\notin\gen y$. Since $|\C(c)|=15$, $\C(c)$ is cyclic of order $15$ and its elements of order $5$ are the generators of $\gen y$, so $[c,y']\ne1$. Then $c-y-t-y'$ is an induced $P_4$: $c\sim y$, $y\sim t$, $t\sim y'$ (commuting, different prime orders); $c\not\sim t$, $c\not\sim y'$ (non-commuting); $y\not\sim y'$ (distinct subgroups of order $5$).
	\end{proof}
	
	\begin{lemma}\label{lem:u38}
		$\D(\PSU_3(8))$ is not a cograph.
	\end{lemma}
	\begin{proof}
		Let $G=\PSU_3(8)$, $|G|=5515776$; the centre of $\SU_3(8)$ is $\mu_3$. Let $\lambda\in\mu_9\subset\mathbb F_{64}^*$ have order $9$ and let $y$ be the image of $\operatorname{diag}(\lambda,\lambda,\lambda^{-2})$ (an orthonormal basis as in Proposition~\ref{prop:su3}). Then $y^3=\operatorname{diag}(\lambda^3,\lambda^3,\lambda^{-6})$ is scalar ($\lambda^{-6}=\lambda^3$), so $y$ has order $3$ in $G$. If $gyg^{-1}=yz$ with $z$ a central scalar, comparing the repeated eigenvalue forces $z=1$; hence $\C_G(y)$ is the image of $S(\GU_2(8)\times\GU_1(8))\cong\GU_2(8)$, of order $8\cdot9\cdot63/3=1512=2^3\cdot3^3\cdot7$, and $|\mathrm N_G(\gen y)|\le3024$ has $2$-part at most $16$. The group $\SU_2(8)\cong\SL_2(8)$ acting on $\gen{e_1,e_2}$ centralizes $y$. Let $t\in\SU_2(8)$ be a transvection (an involution) and $c\in\SU_2(8)$ an element of order $7$. 
		
		The element $c$ has three distinct eigenvalues $a,a^{-1},1$ ($a$ of order $7$) interchanged by $x\mapsto x^{-8}$, so it lies in a maximal torus of $\SU_3(8)$ of order $q^2-1=63$, which is cyclic; its image in $G$ is cyclic of order $21$, and it is the full centralizer: $gcg^{-1}=cz$ with $z$ of order $3$ is impossible since the eigenvalue sets differ. Thus $\C_G(c)\cong C_{21}$ has odd order, so $c$ and $t$ do not commute, and the only subgroup of order $3$ in $\C_G(c)$ is $\gen y$ (as $y\in\C_G(c)$).
		
		The involution $t$ is a transvection with isotropic centre $v\in\gen{e_1,e_2}$, so $t\in Z(P)$ for the Sylow $2$-subgroup $P$ of order $2^9$ of the stabilizer of $\gen v$; hence $P\le\C_G(t)$. Since $|\mathrm N_G(\gen y)|_2\le16<2^9$, some $x\in P$ does not normalize $\gen y$, and $y'=xyx^{-1}$ is an element of order $3$ commuting with $t$ with $y'\notin\gen y$. (These facts are consistent with the ATLAS: $|\C(2A)|=1536$, a class of elements of order $7$ with centralizer order $21$, and a class of elements of order $3$ with centralizer order $1512$.)
		
		Now $c-y-t-y'$ is an induced $P_4$: $c\sim y$, $y\sim t$, $t\sim y'$ are commutations between elements of different prime orders; $c\not\sim t$ as shown; $c\not\sim y'$ since $y'\notin\gen y$ is not in $\C_G(c)$; and $y\not\sim y'$ as they generate distinct subgroups of order $3$.
	\end{proof}
	
	\begin{proposition}\label{prop:su3}
		$\D(\PSU_3(q))$ is not a cograph for $q\ge3$ (and $\D(\SU_3(q))$ is not a cograph for $q\ge3$).
	\end{proposition}
	\begin{proof}
		Work in an orthonormal basis $e_1,e_2,e_3$ of the hermitian space, so $\SU_3(q)$ contains the diagonal torus $\{\operatorname{diag}(a,b,c):a,b,c\in\mu_{q+1},abc=1\}$ and $\SU_2(q)\cong\SL_2(q)$ acting on $\gen{e_1,e_2}$. Let $u\in\SU_2(q)$ be a unitary transvection (order $p$); $u=I+N$ with $N$ of rank one given by an isotropic vector, so $N_{12}\ne0$.
		
		\emph{Case $3\nmid q+1$} ($\PSU_3(q)=\SU_3(q)$). The scalars $s_\lambda=\operatorname{diag}(\lambda,\lambda,\lambda^{-2})$, $\lambda\in\mu_{q+1}$, commute with $u$ and $us_\lambda$ has order $p\cdot\operatorname{ord}\lambda$; taking $\lambda$ of order $q+1$, $p(q+1)\in\Aset$ forces $q+1$ prime, so $q$ is even. The cyclic subgroup of order $q^2-1$ of $\GU_2(q)\hookrightarrow\SU_3(q)$ gives an element of order $q^2-1=(q-1)(q+1)\in\Aset$, so $q-1$ is prime too ($q\ge3$ excludes $q-1=1$). The odd numbers $q-1,q+1$ are twin primes, and one of any three consecutive odd numbers is divisible by $3$, so $q-1=3$, i.e.\ $q=4$. For $q=4$ see Lemma~\ref{lem:u34} above (an argument from ATLAS data).
		
		\emph{Case $3\mid q+1$.} Suppose $q+1$ has a prime divisor $\ell\ne3$. Let $\omega,\lambda\in\mu_{q+1}$ have orders $3,\ell$ and put (images in $\PSU_3(q)$)
		\[u,\quad s=\operatorname{diag}(\lambda,\lambda,\lambda^{-2}),\quad z=\operatorname{diag}(1,\omega,\omega^{-1}),\quad s''=\operatorname{diag}(\lambda,1,\lambda^{-1}).\]
		Exactly as for $\PSL_3(q)$: $s,s''$ have order $\ell$, $z$ order $3$, $u$ order $p\notin\{\ell,3\}$ ($p\nmid q+1$); $u$ commutes with $s$, not with $z$, $s''$ (conjugation multiplies the entry $N_{12}\ne0$ by $\omega^{-1}$ resp.\ $\lambda$, and a unipotent matrix times a scalar is not unipotent unless the scalar is $1$); $\gen s\ne\gen{s''}$ (as for $\PSL_3(q)$). So $u-s-z-s''$ is an induced $P_4$. Hence $q+1=3^a$, i.e.\ $q=8$ ($2^f+1=3^a$ with $f\ge2$ forces $f=3$; $q$ odd is impossible since $q+1$ is even). For $q=8$, $\PSU_3(8)$ fails by Lemma~\ref{lem:u38} above; and $\SU_3(8)$ (centre of order $3$) contains a regular unipotent element of order $4$ times a central element of order $3$, i.e.\ an element of order $12$. (For $q\ne8$ the same path lies in $\SU_3(q)$: its edges are commutations, which persist in $\SU_3(q)$, and non-commutation modulo the centre implies non-commutation in $\SU_3(q)$.)
	\end{proof}
	\begin{remark}
		For $q=5$ this gives a hand proof for $\PSU_3(5)$ ($\ell=2$, $p=5$): $u-\operatorname{diag}(-1,-1,1)-\operatorname{diag}(1,\omega,\omega^{-1})-\operatorname{diag}(-1,1,-1)$.
	\end{remark}
	
	\begin{proposition}\label{prop:su32}
		$\D(\SU_3(2))$ is not a cograph, hence not chordal; here $\SU_3(2)\cong3^{1+2}{:}Q_8$ has order $216$, while $\PSU_3(2)\cong3^2{:}Q_8$ has element orders $1,2,3,4$ and is EPPO (and not simple).
	\end{proposition}
	\begin{proof}
		The centre $Z$ of $\SU_3(2)$ has order $\gcd(3,q+1)=3$. The quotient $\SU_3(2)/Z\cong\PSU_3(2)\cong3^2{:}Q_8$ has elements of order $4$; so there is $g\in\SU_3(2)$ with $gZ$ of order $4$, hence $|g|\in\{4,12\}$, and after replacing $g$ by $g^3$ if $|g|=12$ we may assume $|g|=4$. For $z\in Z$ of order $3$ the element $zg$ has order $12\notin\Aset$, so $\D(\SU_3(2))$ is not a cograph by Lemma~\ref{lem:ord}. (GAP confirms that the element orders of $\SU_3(2)$ are $1,2,3,4,6,12$.)
	\end{proof}
	
	\begin{corollary}\label{cor:psun}
		For $n\ge4$, $\D(\PSU_n(q))$ is not a cograph.
	\end{corollary}
	\begin{proof}
		For $q\ge3$ embed $\SU_3(q)$ by a block and use Prop.~\ref{prop:su3}; for $q=2$, $\PSU_4(2)\cong\PSp_4(3)$ has an element of order $12$ and $\PSU_n(2)\ge\PSU_4(2)$ for $n\ge4$.
	\end{proof}
	
	\subsection{Symplectic and orthogonal groups}
	
	\begin{proposition}\label{prop:sp}
		For $n\ge2$, $\D(\PSp_{2n}(q))$ is not a cograph. (Here $\PSp_4(2)\cong\Sym_6$ is not simple; its derived subgroup $\PSp_4(2)'\cong\Alt_6$ is a simple cograph group, treated in Proposition~\ref{prop:alt}.)
	\end{proposition}
	\begin{proof}
		\emph{$q$ even.} $\PSp_{2n}(q)=\Sp_{2n}(q)\ge\Sp_4(q)\ge\Sp_4(2)\cong\Sym_6$ (subfield subgroup and block embedding), which is not a cograph (Prop.~\ref{prop:alt}).
		
		\emph{$q$ odd.} $\Sp_4(q)\ge\GL_2(q)$ via $A\mapsto\operatorname{diag}(A,A^{-T})$. In $\PSp_4(q)$ (centre $\pm1$) the images of $u\cdot\operatorname{diag}(\lambda I_2,\lambda^{-1}I_2)$ ($u$ a transvection of order $p$) have order $p\cdot\operatorname{ord}(\lambda)/\gcd(2,\operatorname{ord}\lambda)$, so $(q-1)/2\in\{1\}\cup\text{primes}$; the image of a Singer element has order $\frac{q-1}2(q+1)$, which for $q\ge5$ is not in $\Aset$: write $\ell=(q-1)/2$, a prime; if $\ell=2$ ($q=5$) the order is $12$, and if $\ell$ is odd then $q+1=2(\ell+1)$ with $\ell+1$ even, so the order $\ell(q+1)=2\ell(\ell+1)$ is divisible by $4\ell$ and therefore not in $\Aset$. For $q=3$, $\PSp_4(3)\cong\PSU_4(2)$ has an element of order $12$. For $n\ge3$, $\Sp_4(q)\hookrightarrow\PSp_{2n}(q)$ by a block (no centre), and $\Sp_4(q)$, $q$ odd, is not a cograph: the same $\GL_2$ argument without the quotient gives $q=3$ and $\Sp_4(3)\ge\Sp_2(3)\times\Sp_2(3)=\SL_2(3)\times\SL_2(3)$ has an element of order $12$ (an element of order $4$ in one factor times one of order $3$ in the other).
	\end{proof}
	
	\begin{proposition}\label{prop:orth}
		Let $G=\Omega_{2n+1}(q)$ ($n\ge3$) or $P\Omega^\pm_{2n}(q)$ ($n\ge4$). Then $\D(G)$ is not a cograph. The remaining small cases are covered by $\Omega_3(q)\cong\PSL_2(q)$, $P\Omega_4^-(q)\cong\PSL_2(q^2)$, $\Omega_5(q)\cong\PSp_4(q)$, $P\Omega_6^+(q)\cong\PSL_4(q)$, $P\Omega_6^-(q)\cong\PSU_4(q)$.
	\end{proposition}
	\begin{proof}
		For $q\ge3$, $\SL_3(q)$ embeds in the orthogonal group via $g\mapsto g\oplus g^{-T}\oplus1$; since $\SL_3(q)$ is perfect, its image lies in the derived subgroup $\Omega$. It meets the centre trivially and is not a cograph (Prop.~\ref{prop:sl3}). For $q=2$, $\Omega_{2n+1}(2)\cong\Sp_{2n}(2)\ge\Sp_4(2)\cong\Sym_6$; and for $\Omega^\pm_{2n}(2)$ ($n\ge4$) the stabilizer of a non-singular vector contains $\Sp_{2n-2}(2)$, which is simple for $n\ge4$ and hence lies in the index-$2$ subgroup $\Omega^\pm_{2n}(2)$; it contains $\Sp_4(2)\cong\Sym_6$.
	\end{proof}
	
	\subsection{Exceptional groups, Ree and Tits groups}
	
	\begin{proposition}\label{prop:ree}
		$\D(^2G_2(q))$ is not a cograph for $q=3^{2m+1}\ge27$.
	\end{proposition}
	\begin{proof}
		An involution $t$ has $\C(t)\cong C_2\times\PSL_2(q)$. Since $q\equiv3\pmod8$, $m_e=(q+1)/2=2\cdot\frac{q+1}4$ with $\frac{q+1}4>1$ odd, and $m_o=(q-1)/2>1$. Apply Lemma~\ref{lem:L2}. (For $q=27$ also confirmed by GAP.)
	\end{proof}
	
	\begin{proposition}\label{prop:exc}
		$\D(G)$ is not a cograph for the following simple groups: $G_2(q)$ ($q\ge3$), $G_2(2)'\cong\PSU_3(3)$, $^3D_4(q)$, $F_4(q)$, $^2F_4(q)$ and the Tits group, $E_6(q),{}^2E_6(q),E_7(q),E_8(q)$.
	\end{proposition}
	\begin{proof}
		$G_2(q)\ge\SL_3(q)$ (Cooperstein, Kleidman~\cite{cooperstein,kleidman-g2}) and $^3D_4(q)\ge G_2(q)$ (Kleidman~\cite{kleidman-3d4}) for $q\ge3$ (Prop.~\ref{prop:sl3} applies to all $q\ge3$); $^3D_4(2)$ has an element of order $12$; $G_2(2)'=\PSU_3(3)$ has one too. $F_4(q)\ge{}^3D_4(q)\ge G_2(q)\ge\SL_3(q)$ for $q\ge3$, and $\D(\SL_3(q))$ is not a cograph by Prop.~\ref{prop:sl3}; for $q=2$, $F_4(2)\ge{}^3D_4(2)$, which has an element of order $12$. The Tits group has an element of order $12$ and $^2F_4(q)\ge{}^2F_4(2)'$. $F_4(q)$ lies in $E_6(q)$ and in ${}^2E_6(q)$ as the fixed points of a graph automorphism, and $E_6(q)\le E_7(q)\le E_8(q)$ (Carter~\cite{carter}); since $F_4(q)$ is simple, it embeds in each central quotient, so $\D(E_6(q))$, $\D({}^2E_6(q))$, $\D(E_7(q))$, $\D(E_8(q))$ are not cographs by Lemma~\ref{lem:sub}.
	\end{proof}
	
	\subsection{Sporadic groups}
	
	By the character tables of the ATLAS (via GAP's CTblLib), each of the $21$ sporadic groups other than $M_{11},M_{12},M_{22},M_{23},J_1$ has an element of an order outside $\Aset$, namely of order $12$; Table~\ref{tab:spor} lists the groups with some of the orders outside $\Aset$. Hence $\D$ is not a cograph for these groups (Lemma~\ref{lem:ord}); the same holds for the Tits group (order $12$).
	
	\begin{table}[ht]
		\centering\small
		\begin{tabular}{@{}ll@{\qquad}ll@{}}
			\toprule
			group & orders $\notin\Aset$ & group & orders $\notin\Aset$\\
			\midrule
			$J_2$, $J_3$, $M_{24}$ & $12$ & $Co_3$ & $12,18,20,24,30$\\
			$HS$ & $12,20$ & $Fi_{22}$ & $12,18,20,24,30$\\
			$McL$ & $12,30$ & $Fi_{23}$ & $12,18,20,24,28,30,36,42,60$\\
			$He$ & $12,28$ & $Fi_{24}'$ & $12,18,20,24,28,30,36,42,45,60$\\
			$Ru$ & $12,20,24$ & $HN$ & $12,20,30,40$\\
			$Suz$ & $12,18,20,24$ & $Ly$ & $12,18,20,24,28,30,40,42$\\
			$O'N$ & $12,20,28$ & $Th$ & $12,18,20,24,28,30,36$\\
			$J_4$ & $12,20,24,28,30,40,42,44,66$ & $B$ & $12,18,20,24,28,30,\dots$\\
			$Co_1$ & $12,18,20,24,28,30,36,40,42,60$ & $M$ & $12,18,20,24,28,30,\dots$\\
			$Co_2$ & $12,18,20,24,28,30$ & & \\
			\bottomrule
		\end{tabular}
		\caption{Element orders outside $\Aset$ in the $21$ sporadic groups other than $M_{11},M_{12},M_{22},M_{23},J_1$ (from the ATLAS via GAP; every group has an element of order $12$).}\label{tab:spor}
	\end{table}
	The five exceptions satisfy (i) of Theorem~\ref{thm:cocrit}. 
	
	\emph{$J_1$} (orders $1,2,3,5,6,7,10,11,15,19$): by Lemma~\ref{lem:path}; $J_1$ has a unique class $2A$ of involutions and a unique class $3A$, and elements of orders $6,10,15$, so every involution $t$ commutes with some $d$ of order $5$ and some $y$ of order $3$, and every $y$ of order $3$ commutes with some $c$ of order $5$; thus $d-t-y-c$ is an induced $P_4$.
	
	\emph{$M_{11}$}: $|M_{11}|=7920$ has one class of involutions ($165$ elements, $\C(t)\cong\GL_2(3)$) and one class $3A$ of $440$ elements. $\GL_2(3)$ has $8$ elements of order $3$, so counting pairs of commuting (involution, $3$-element) shows each $3$-element commutes with $165\cdot8/440=3$ involutions. Let $u_1,u_2\in\C(t)$ be elements of order $3$ generating distinct Sylow $3$-subgroups of $\C(t)$; then $\gen{u_1,u_2}\cong\SL_2(3)$, which contains the central involution $t$ of $\GL_2(3)$ (so $t\in\gen{u_1,u_2}$); hence $\C_{M_{11}}(\gen{u_1,u_2})\le\C(t)$, and inside $\C(t)\cong\GL_2(3)$ it equals $Z(\GL_2(3))=\gen t$. Choose an involution $t'\ne t$ commuting with $u_1$. If $t'$ also commuted with $u_2$, it centralizes $\SL_2(3)$, hence lie in $\gen t$. So $u_2-t-u_1-t'$ is an induced $P_4$.
	
	\emph{$M_{12}$, $M_{23}$} contain $M_{11}$ (Lemma~\ref{lem:sub}).
	
	\emph{$M_{22}$} contains the maximal subgroup $H=2^4{:}A_6$ (ATLAS; order $5760$), where $A_6$ acts on $V=2^4$ as on the even-weight vectors of $\mathbb F_2^6$ modulo the all-ones vector (the other $4$-dimensional $\mathbb F_2A_6$-module differs by an outer automorphism of $A_6$ and gives an isomorphic semidirect product). The nonzero vectors of $V$ are the classes $[ij]=e_i+e_j$ of the $15$ duads, and $a\in A_6$ commutes with $[ij]$ if and only if $a$ fixes the set $\{i,j\}$. Then \[(123)\;-\;[56]\;-\;(124)\;-\;[35]\] is an induced $P_4$ of $\D(H)$: $(123)$ and $(124)$ fix $[56]$, and $(124)$ fixes $[35]$ while $(123)$ does not (it sends $[35]$ to $[15]$); the $3$-cycles $(123),(124)$ do not commute, so are non-adjacent; $[56]\ne[35]$ are distinct involutions, hence non-adjacent. By Lemma~\ref{lem:sub}, $\D(M_{22})$ is not a cograph.
	
	\subsection{Proof of Theorem~\ref{thm:E}}\label{sec:proofE}
	Table~\ref{tab:cls} lists each family once, up to the standard isomorphisms $\PSL_2(4)\cong\PSL_2(5)\cong\Alt(5)$, $\PSL_2(9)\cong\Alt(6)\cong\PSp_4(2)'$, $\PSL_3(2)\cong\PSL_2(7)$, $\PSL_4(2)\cong\Alt(8)$, $\PSU_4(2)\cong\PSp_4(3)$, ${}^2G_2(3)'\cong\PSL_2(8)$, $\Omega_3(q)\cong\PSL_2(q)$, $P\Omega_4^-(q)\cong\PSL_2(q^2)$, $\Omega_5(q)\cong\PSp_4(q)$, $P\Omega_6^+(q)\cong\PSL_4(q)$, $P\Omega_6^-(q)\cong\PSU_4(q)$ and $\PSU_3(3)\cong G_2(2)'$; a group occurring in several rows receives the same verdict in each.
	
	\begin{table}[ht]
		\centering\small
		\begin{tabular}{@{}p{5.6cm}p{2.6cm}p{2.6cm}p{3.2cm}@{}}
			\toprule
			Simple group $S$ & $\D(S)$ cograph? & $\D(S)$ chordal? & Reference\\
			\midrule
			$C_p$ & yes ($\emptyset$) & yes ($\emptyset$) & EPPO\\
			$\Alt(5)$, $\Alt(6)$ & yes ($\emptyset$) & yes ($\emptyset$) & Prop.~\ref{prop:alt}\\
			$\Alt(7)$ & yes & no & Props.~\ref{prop:alt}, \ref{prop:alt7}\\
			$\Alt(n)$, $n\ge8$ & no & no & Prop.~\ref{prop:alt}\\
			$\PSL_2(q)$, $q\ge4$ & if and only if $(q\pm1)/d\in\Aset$ & if and only if $(q\pm1)/d\in\Pset$ & Prop.~\ref{prop:psl2}\\
			$\Sz(q)$, $q\ge8$ & if and only if $q-1$, $q\pm r+1\in\Aset$ & if and only if $q=8,32$ & Prop.~\ref{prop:sz}\\
			$\PSL_3(4)$ & yes ($\emptyset$) & yes ($\emptyset$) & Prop.~\ref{prop:sl3}\\
			$\PSL_3(q)$, $q\ne2,4$; $\PSL_n(q)$, $n\ge4$ & no & no & Prop.~\ref{prop:sl3}, Cor.~\ref{cor:psln}\\
			$\PSU_n(q)$, $n\ge3$ & no & no & Prop.~\ref{prop:su3}, Cor.~\ref{cor:psun}\\
			$\PSp_{2n}(q)$, $n\ge2$ & no & no & Prop.~\ref{prop:sp}\\
			$\Omega_{2n+1}(q)$, $n\ge3$; $P\Omega^\pm_{2n}(q)$, $n\ge4$ & no & no & Prop.~\ref{prop:orth}\\
			${}^2G_2(q)$, $q\ge27$; $G_2(q)$, $q\ge3$; ${}^3D_4(q)$; $F_4(q)$; ${}^2F_4(q)$, ${}^2F_4(2)'$; $E_6,{}^2E_6,E_7,E_8$ & no & no & Props.~\ref{prop:ree}, \ref{prop:exc}\\
			sporadic groups & no & no & \S\ref{sec:simple}\\
			\bottomrule
		\end{tabular}
		\caption{Cograph and chordal behaviour of $\D(S)$ for finite simple groups $S$ ($d=\gcd(2,q-1)$, $r=\sqrt{2q}$).}\label{tab:cls}
	\end{table}
	
	\begin{proof}[Proof of Theorem~\ref{thm:E}(a)]
		This is the content of the preceding subsections, collected in Table~\ref{tab:cls}: $\Alt(n)$ by Proposition~\ref{prop:alt}; $\PSL_2(q)$ by Proposition~\ref{prop:psl2}(a); $\Sz(q)$ by Proposition~\ref{prop:sz}(a); $\PSL_n(q)$ with $n\ge3$ by Proposition~\ref{prop:sl3} and Corollary~\ref{cor:psln}; $\PSU_n(q)$ with $n\ge3$ by Proposition~\ref{prop:su3} and Corollary~\ref{cor:psun}; $\PSp_{2n}(q)$ and the orthogonal groups by Propositions~\ref{prop:sp} and \ref{prop:orth}; the Ree, Tits and other exceptional groups by Propositions~\ref{prop:ree} and \ref{prop:exc}; the sporadic groups by the discussion above. Here $\PSL_3(4)$ has element orders $1,2,3,4,5,7$ and $\D(\PSL_3(4))=\emptyset$, and $\Alt(5),\Alt(6),C_p$ are EPPO.\qed
	\end{proof}
	
	\begin{proof}[Proof of Theorem~\ref{thm:E}(b)]
		Let $\D(S)$ be chordal. By Proposition~\ref{prop:chordal} it is a cograph, so $S$ is one of the groups in (a). The groups $C_p$, $\Alt(5)$, $\Alt(6)$ and $\PSL_3(4)$ are EPPO. $\D(\Alt(7))$ is not chordal (Proposition~\ref{prop:alt7}). For $\PSL_2(q)$ and $\Sz(q)$ the conditions are those of Proposition~\ref{prop:psl2}(b) and Proposition~\ref{prop:sz}(b). Conversely these groups have chordal $\D$ by the same propositions. Separating the groups with $\D=\emptyset$ (Lemma~\ref{lem:psl2arith}, Proposition~\ref{prop:psl2}(c), Proposition~\ref{prop:sz}(b)) gives (b)(i) and (b)(ii); in (b)(ii) the components are stars by Proposition~\ref{prop:psl2}.\qed
	\end{proof}
	
	\begin{remark}\label{rem:simple}
		Theorem~\ref{thm:crit2} also explains the chordal case for simple groups: in $\PSL_2(q)$ and $\Sz(q)$ condition (B) is automatic (an element of odd prime order has as centralizer a cyclic torus or an elementary abelian group of odd order, so at most one involution commutes with it), so only (A) matters, which is the condition on the tori in Propositions~\ref{prop:psl2} and \ref{prop:sz}; in $\Alt(7)$ condition (A) holds but (B) fails. The statement that $\D(\PSL_n(q))$ ($n\ge3$) or $\D(\PSU_n(q))$ ($n\ge3$) is never a cograph is false for $\PSL_3(2)\cong\PSL_2(7)$, $\PSL_3(4)$ and $\PSU_3(2)$ (not simple); and ``orthogonal groups'' must be taken of rank $\ge3$, since $\Omega_3(q)\cong\PSL_2(q)$ and $P\Omega_4^-(q)\cong\PSL_2(q^2)$ can have cograph or chordal $\D$.
	\end{remark}

	\section*{Acknowledgments}
	The author gratefully acknowledges the financial support provided by the Anusandhan National Research Foundation (ANRF), India, under the National Postdoctoral Fellowship Scheme (File No.\ PDF/2025/006751). The author also acknowledges the excellent research facilities provided by the Department of Mathematics, IIT Hyderabad.

	\section*{Statements and Declarations}
	
	\noindent\textbf{Competing Interests.} The authors have no competing interests to declare that are
	relevant to the content of this article.
	
	\section*{Data Availability}
	
	Data sharing is not applicable to this article, as no datasets were used or generated during this
	study.

\end{document}